\pdfoutput=1
\documentclass[11pt]{article}

\usepackage[a4paper,margin=2.6cm]{geometry}
\usepackage[T1]{fontenc}
\usepackage{lmodern}
\usepackage{amsmath,amssymb,amsthm,mathtools}
\usepackage{graphicx}
\usepackage{booktabs,tabularx,array}
\usepackage{enumitem}
\usepackage{xcolor}
\usepackage{tikz}
\usetikzlibrary{arrows.meta,calc,decorations.pathreplacing,positioning}
\usepackage{siunitx}
\usepackage[font=small,labelfont=bf]{caption}
\usepackage{microtype}
\usepackage{fancyhdr}
\newcommand{\AuthorsCS}{Chaitanya Chhabra and Srinjoy Som}
\newcommand{\AuthorsSC}{Srinjoy Som and Chaitanya Chhabra}
\newcommand{\AuthorsHere}{\ifodd\value{page}\AuthorsCS\else\AuthorsSC\fi}
\fancypagestyle{plain}{\fancyhf{}\fancyhead[L]{\footnotesize\AuthorsHere}\fancyfoot[C]{\thepage}}
\usepackage{flafter}
\usepackage[hidelinks,pdfauthor={Chaitanya Chhabra and Srinjoy Som},pdftitle={The knot 5\_2 needs 36 steps on the cubic lattice}]{hyperref}
\usepackage[capitalise,nameinlink,noabbrev]{cleveref}
\usepackage{listings}
\theoremstyle{plain}
\newtheorem{theorem}{Theorem}[section]
\newtheorem{lemma}[theorem]{Lemma}
\newtheorem{corollary}[theorem]{Corollary}
\newtheorem{proposition}[theorem]{Proposition}
\theoremstyle{definition}
\newtheorem{definition}[theorem]{Definition}
\newtheorem{example}[theorem]{Example}
\theoremstyle{remark}
\newtheorem{remark}[theorem]{Remark}

\newenvironment{notconvinced}{\par\emph{Not convinced?} }{\par}
\newcommand{\Len}{\operatorname{Len}}
\newcommand{\word}[1]{\texttt{#1}}
\newcommand{\Z}{\mathbb{Z}}
\newcommand{\R}{\mathbb{R}}
\newcommand{\lean}[1]{\texttt{#1}}
\definecolor{srclink}{RGB}{176,82,20}
\newcommand{\ArchiveSHA}{1539f8c09f6c56bf29a4f9295085eb996e4058a6}
\newcommand{\ArchiveURL}{https://github.com/srinjoysom11/-K-NOT_THEORY}
\newcommand{\lsrc}[3]{\href{\ArchiveURL/blob/\ArchiveSHA/research/exact/#1\#L#2}{\textcolor{srclink}{#3}}}
\newcommand{\lfile}[2]{\href{\ArchiveURL/blob/\ArchiveSHA/research/exact/#1}{\textcolor{srclink}{#2}}}
\newcommand{\ltree}[2]{\href{\ArchiveURL/tree/\ArchiveSHA/research/exact/#1}{\textcolor{srclink}{#2}}}
\newcommand{\lroot}[2]{\href{\ArchiveURL/blob/\ArchiveSHA/#1}{\textcolor{srclink}{#2}}}
\newcommand{\Kft}{K_{5_2}}
\newcommand{\dmon}[1]{\textup{DMON#1}}
\newcommand{\psiZ}{\psi_Z}
\newcommand{\psiY}{\psi_Y}
\newcommand{\rev}{\operatorname{rev}}
\newcommand{\NWords}{\num{33000}}
\newcommand{\NNodes}{\num{2.27e12}}
\newcommand{\NodeBase}{2.493}
\newcommand{\NodeConst}{5.67\times 10^{-2}}
\newcommand{\NodeRatio}{6.21}
\newcommand{\WordBase}{1.836}
\newcommand{\WordConst}{2.68\times 10^{-5}}
\newcommand{\RatioFirst}{5.1}
\newcommand{\RatioLast}{6.8}

\newcommand{\CertF}{\begin{pmatrix}-1&2&-1\\-1&-1&2\\2&-1&-1\end{pmatrix}}
\newcommand{\CertFmod}{\begin{pmatrix}6&2&6\\6&6&2\\2&6&6\end{pmatrix}}
\newcommand{\CertL}{\begin{pmatrix}3&5&0\\5&3&0\end{pmatrix}}
\newcommand{\CertLF}{\begin{pmatrix}6&1&0\\6&0&1\end{pmatrix}}

\definecolor{zverm}{HTML}{D55E00}\definecolor{zblue}{HTML}{0072B2}
\tikzset{
  knot/.style={line width=1.5pt, line cap=round, line join=round},
  edge/.style={line width=1.5pt, line cap=round, color=black!85},
  new/.style={line width=1.5pt, line cap=round, color=zverm},
  ghost/.style={line width=0.6pt, dashed, color=black!45},
  vtx/.style={circle, fill=black, inner sep=1.4pt},
  free/.style={circle, draw=black, fill=white, inner sep=1.4pt, line width=0.6pt},
  site/.style={circle, draw=zverm, fill=white, inner sep=1.6pt, line width=0.9pt},
  lbl/.style={font=\footnotesize},
  tri/.style={fill=blue!12},
  tri2/.style={fill=orange!18},
  mv/.style={-{Stealth[length=2.2mm]}, line width=0.7pt, color=zverm},
  stp/.style={-{Stealth[length=2.6mm]}, line width=0.7pt},
}
\tikzset{iso/.style={x={(1cm,0cm)},y={(0.42cm,0.30cm)},z={(0cm,1cm)}}}

\newcommand{\FigDelta}{%
\begin{tikzpicture}[scale=1.0]
\begin{scope}
  \fill[tri] (0,0) -- (2,0) -- (1.1,1.25) -- cycle;
  \draw[knot] (-0.9,-0.7) .. controls (-0.5,-0.2) .. (0,0) -- (2,0) .. controls (2.5,0.2) .. (2.9,0.8);
  \draw[knot] (-0.6,1.9) .. controls (0.6,2.3) and (1.8,1.7) .. (2.8,2.1);
  \node[vtx] at (0,0) {}; \node[vtx] at (2,0) {};
  \node[lbl,below] at (0,-0.05) {$a$}; \node[lbl,below] at (2,-0.05) {$b$};
  \node[free] at (1.1,1.25) {}; \node[lbl,above left] at (1.1,1.25) {$c$};
  \node[lbl] at (1,-0.75) {(a) before};
\end{scope}
\draw[stp] (3.15,0.5) -- (3.85,0.5);
\begin{scope}[xshift=4.9cm]
  \fill[tri] (0,0) -- (2,0) -- (1.1,1.25) -- cycle;
  \draw[ghost] (0,0) -- (2,0);
  \draw[knot] (-0.9,-0.7) .. controls (-0.5,-0.2) .. (0,0) -- (1.1,1.25) -- (2,0) .. controls (2.5,0.2) .. (2.9,0.8);
  \draw[knot] (-0.6,1.9) .. controls (0.6,2.3) and (1.8,1.7) .. (2.8,2.1);
  \node[vtx] at (0,0) {}; \node[vtx] at (2,0) {}; \node[vtx] at (1.1,1.25) {};
  \node[lbl,below] at (0,-0.05) {$a$}; \node[lbl,below] at (2,-0.05) {$b$};
  \node[lbl,above left] at (1.1,1.25) {$c$};
  \node[lbl] at (1,-0.75) {(b) after};
\end{scope}
\begin{scope}[xshift=10.0cm]
  \fill[tri] (0,0) -- (2,0) -- (1.1,1.25) -- cycle;
  \draw[knot] (-0.9,-0.7) .. controls (-0.5,-0.2) .. (0,0) -- (2,0) .. controls (2.5,0.2) .. (2.9,0.8);
  \draw[knot] (0.72,-0.45) -- (0.76,0.40);
  \draw[knot,densely dotted] (0.76,0.40) -- (0.80,1.0);
  \draw[knot] (0.80,1.0) -- (0.86,2.2);
  \node[circle,fill=zverm,inner sep=1.3pt] at (0.765,0.5) {};
  \node[vtx] at (0,0) {}; \node[vtx] at (2,0) {};
  \node[lbl,below] at (-0.05,-0.05) {$a$}; \node[lbl,below] at (2,-0.05) {$b$};
  \node[lbl,right] at (1.35,1.25) {$c$}; \node[free] at (1.1,1.25) {};
  \node[lbl,align=center,anchor=north] at (1,-0.6) {(c) not allowed: another\\ part of $K$ pierces $abc$};
\end{scope}
\end{tikzpicture}}

\newcommand{\FigFlipDelta}{%
\begin{tikzpicture}[scale=1.15]
\foreach \k in {0,1,2} {
\begin{scope}[xshift=\k*3.6cm]
  \draw[edge] (0,-0.75) -- (0,0); \draw[edge] (1,1) -- (1.75,1);
  \ifnum\k=0 \draw[edge] (0,0) -- (0,1) -- (1,1); \draw[ghost] (0,0) -- (1,0) -- (1,1); \fi
  \ifnum\k=1 \fill[tri] (0,0) -- (0,1) -- (1,1) -- cycle; \draw[ghost] (0,0) -- (0,1) -- (1,1); \draw[edge] (0,0) -- (1,1); \fi
  \ifnum\k=2 \fill[tri2] (0,0) -- (1,0) -- (1,1) -- cycle; \draw[ghost] (0,0) -- (1,1); \draw[edge] (0,0) -- (1,0) -- (1,1); \fi
  \node[vtx] at (0,0) {}; \node[vtx] at (1,1) {};
  \ifnum\k=0 \node[vtx] at (0,1) {}; \node[free] at (1,0) {}; \fi
  \ifnum\k=1 \node[free] at (0,1) {}; \node[free] at (1,0) {}; \fi
  \ifnum\k=2 \node[free] at (0,1) {}; \node[vtx] at (1,0) {}; \fi
  \node[lbl,left] at (-0.05,0) {$v_{i-1}$}; \node[lbl,above left] at (0,1) {$v_i$};
  \node[lbl,above] at (1,1.05) {$v_{i+1}$}; \node[lbl,below right] at (1,0) {$v'$};
\end{scope}}
\node[lbl] at (0.5,-1.15) {(a) $|w|$};
\node[lbl,align=center] at (4.1,-1.2) {(b) first $\Delta$-move:\\ triangle $v_{i-1}v_iv_{i+1}$};
\node[lbl,align=center] at (7.7,-1.2) {(c) second $\Delta$-move:\\ triangle $v_{i-1}v'v_{i+1}$};
\draw[stp] (2.05,0.5) -- (2.75,0.5); \draw[stp] (5.65,0.5) -- (6.35,0.5);
\begin{scope}[yshift=-3.3cm]
\foreach \k in {0,1,2} {
\begin{scope}[xshift=\k*3.6cm]
  \draw[edge] (0,-0.75) -- (0,0); \draw[edge] (1,0) -- (1,-0.75);
  \ifnum\k=0 \draw[edge] (0,0) -- (0,1) -- (1,1) -- (1,0); \draw[ghost] (0,0) -- (1,0); \fi
  \ifnum\k=1 \fill[tri] (0,0) -- (0,1) -- (1,1) -- cycle; \draw[ghost] (0,0) -- (0,1) -- (1,1); \draw[edge] (0,0) -- (1,1) -- (1,0); \fi
  \ifnum\k=2 \fill[tri2] (0,0) -- (1,1) -- (1,0) -- cycle; \draw[ghost] (0,0) -- (1,1) -- (1,0); \draw[edge] (0,0) -- (1,0); \fi
  \node[vtx] at (0,0) {}; \node[vtx] at (1,0) {};
  \ifnum\k<1 \node[vtx] at (0,1) {}; \node[vtx] at (1,1) {}; \fi
  \ifnum\k=1 \node[vtx] at (1,1) {}; \node[free] at (0,1) {}; \fi
  \ifnum\k=2 \node[free] at (0,1) {}; \node[free] at (1,1) {}; \fi
  \node[lbl,left] at (-0.05,0) {$v_{i}$}; \node[lbl,above left] at (0,1) {$v_{i+1}$};
  \node[lbl,above right] at (1,1) {$v_{i+2}$}; \node[lbl,right] at (1.05,0) {$v_{i+3}$};
\end{scope}}
\node[lbl] at (0.5,-1.15) {(d) $|w|$};
\node[lbl,align=center] at (4.1,-1.2) {(e) first $\Delta$-move:\\ triangle $v_iv_{i+1}v_{i+2}$};
\node[lbl,align=center] at (7.7,-1.2) {(f) second $\Delta$-move:\\ triangle $v_iv_{i+2}v_{i+3}$};
\draw[stp] (2.05,0.5) -- (2.75,0.5); \draw[stp] (5.65,0.5) -- (6.35,0.5);
\end{scope}
\end{tikzpicture}}

\newcommand{\PsiPoly}[2]{
}
\newcommand{\FigPsi}{%
\begin{tikzpicture}[scale=0.82]
\begin{scope}
  \draw[help lines, black!12] (-0.5,-0.5) grid (3.5,2.5);
  \fill[blue!12] (1,1) rectangle (2,2);
  \draw[edge] (0,0) -- (3,0) -- (3,1) -- (2,1) -- (2,2) -- (0,2) -- (0,0);
  \foreach \p/\h in {(0,0)/0,(1,0)/0,(2,0)/0,(3,0)/0,(3,1)/1,(2,1)/1,(2,2)/2,(1,2)/2,(0,2)/2,(0,1)/1}
     { \node[vtx] at \p {}; }
  \node[free] at (1,1) {};
  \node[lbl,above] at (2,2.05) {$v_6$}; \node[lbl,right] at (3,1) {$v_4$}; \node[lbl,below right] at (2,1) {$v_5$};
  \node[lbl,below] at (0,-0.1) {$v_0$}; \node[lbl,left] at (1,1) {$v'$};
  \draw[mv] (1.92,1.92) -- (1.12,1.12);
  \node[lbl,align=left,anchor=north west] at (-0.55,-0.75) {heights $z(v_0),\dots,z(v_9)$:\\ $0,0,0,0,1,1,\mathbf 2,2,2,1$\\ $\psi_Z=9$};
  \node[lbl] at (1.5,3.0) {(a) before the flip at $v_6$};
\end{scope}
\begin{scope}[xshift=6.2cm]
  \draw[help lines, black!12] (-0.5,-0.5) grid (3.5,2.5);
  \draw[ghost] (2,1) -- (2,2) -- (1,2);
  \draw[edge] (0,0) -- (3,0) -- (3,1) -- (2,1) -- (1,1) -- (1,2) -- (0,2) -- (0,0);
  \foreach \p in {(0,0),(1,0),(2,0),(3,0),(3,1),(2,1),(1,1),(1,2),(0,2),(0,1)} { \node[vtx] at \p {}; }
  \node[lbl,left] at (1,1.05) {$v_6'$};
  \node[lbl,align=left,anchor=north west] at (-0.55,-0.75) {heights:\\ $0,0,0,0,1,1,\mathbf 1,2,2,1$\\ $\psi_Z=8$};
  \node[lbl] at (1.5,3.0) {(b) after: $v_6$ replaced by $v'$};
\end{scope}
\draw[->] (10.4,0) -- (10.4,0.65) node[above,lbl] {$z$};
\draw[->] (10.4,0) -- (11.05,0) node[right,lbl] {$x$};
\end{tikzpicture}}

\newcommand{\Corner}[8]{
\begin{tikzpicture}[scale=1.05]
  \fill[blue!12] #1 -- #2 -- #3 -- #4 -- cycle;
  \draw[edge] ($#1!-0.55!#2$) -- #1 -- #2 -- #3 -- ($#3!-0.55!#2$);
  \draw[ghost] #1 -- #4 -- #3;
  \node[vtx] at #1 {}; \node[vtx] at #2 {}; \node[vtx] at #3 {}; \node[free] at #4 {};
  \draw[mv] ($#2!0.14!#4$) -- ($#2!0.82!#4$);
  \node[lbl] at ($#2!-0.28!#4$) {$v_i$}; \node[lbl] at ($#4!-0.3!#2$) {$v'$};
  \node[lbl] at ($#1!-0.42!#3$) {$v_{i-1}$}; \node[lbl] at ($#3!-0.42!#1$) {$v_{i+1}$};
  \draw[->,thin] (2.3,-0.25) -- (2.3,0.3) node[above,lbl] {#6};
  \draw[->,thin] (2.3,-0.25) -- (2.85,-0.25) node[right,lbl] {#7};
  \node[lbl,align=center,text width=5.2cm] at (0.9,-1.45) {#5\\ #8};
\end{tikzpicture}}
\newcommand{\FigCorners}{%
\begin{tabular}{c@{\hspace{1.2cm}}c}
\Corner{(0,0)}{(0,1)}{(1,1)}{(1,0)}{(1) up, then horizontal}{$z$}{$h$}{$v'$ is one unit lower: $\psi_Z$ drops by 1} &
\Corner{(0,1)}{(1,1)}{(1,0)}{(0,0)}{(2) horizontal, then down}{$z$}{$h$}{$v'$ is one unit lower: $\psi_Z$ drops by 1} \\[4mm]
\Corner{(0,0)}{(0,1)}{(1,1)}{(1,0)}{(3) north, then east or west}{$y$}{$x$}{same height; $v'$ is one unit south: $\psi_Y$ drops by 1} &
\Corner{(0,1)}{(1,1)}{(1,0)}{(0,0)}{(4) east or west, then south}{$y$}{$x$}{same height; $v'$ is one unit south: $\psi_Y$ drops by 1}
\end{tabular}}

\newcommand{\CurtainPanel}[3]{
\begin{tikzpicture}[scale=0.72]
  \draw[help lines, black!10] (-0.6,-0.4) grid (3.6,1.4);
  \draw[ghost] (-0.9,-0.3) -- (0,0); \draw[ghost] (3,0) -- (3.9,-0.3);
  \draw[edge] #1;
  \foreach \p in #2 { \node[free] at \p {}; }
  \node[lbl,align=center] at (1.5,-1.15) {#3};
\end{tikzpicture}}
\newcommand{\FigCurtain}{%
\begin{tikzpicture}[scale=0.72]
  \draw[help lines, black!10] (-0.6,-0.4) grid (3.6,1.4);
  \draw[ghost] (-0.9,-0.3) -- (0,0); \draw[ghost] (3,0) -- (3.9,-0.3);
  \draw[edge] (0,0) -- (0,1) -- (3,1) -- (3,0);
  \foreach \p in {(0,0),(0,1),(1,1),(2,1),(3,1),(3,0)} \node[vtx] at \p {};
  \node[free] at (1,0) {}; \node[free] at (2,0) {};
  \node[lbl,below] at (0,-0.05) {$v_0$}; \node[lbl,left] at (0,1) {$v_1$}; \node[lbl,above] at (1,1) {$v_2$};
  \node[lbl,above] at (2,1) {$v_3$}; \node[lbl,right] at (3,1) {$v_4$}; \node[lbl,below] at (3,-0.05) {$v_5$};
  \node[lbl,below] at (1,-0.05) {$v_2{-}a$}; \node[lbl,above] at (2,0.05) {$v_3{-}a$};
  \node[lbl,left] at (0,0.5) {$a$}; \node[lbl,right] at (3,0.5) {$-a$};
  \node[lbl,align=center] at (1.5,-1.15) {(a) $a,s_1,s_2,s_3,-a$\\ \phantom{x}};
\end{tikzpicture}\hfill
\CurtainPanel{(0,0) -- (1,0) -- (1,1) -- (3,1) -- (3,0)}{{(2,0)}}{(b) flip at $v_1$:\\ $s_1,a,s_2,s_3,-a$}%
\hfill\CurtainPanel{(0,0) -- (2,0) -- (2,1) -- (3,1) -- (3,0)}{{}}{(c) flip at $v_2$:\\ $s_1,s_2,a,s_3,-a$}%
\hfill\CurtainPanel{(0,0) -- (3,0)}{{}}{(d) U-turn removed:\\ $s_1,s_2,s_3$}}

\newcommand{\FigOrigin}{%
\begin{tikzpicture}[iso, scale=1.25]
\begin{scope}
  \draw[edge] (0,0,0) -- (1,0,0); \draw[edge] (0,0,0) -- (0,0,1);
  \draw[edge, densely dashed] (1,0,0) .. controls (2.2,0.2,0.3) and (1.8,0.6,1.9) .. (0,0,1);
  \node[vtx] at (0,0,0) {}; \node[vtx] at (1,0,0) {}; \node[vtx] at (0,0,1) {};
  \node[lbl,below left] at (0,0,0) {$v_0=0$};
  \draw[stp,zverm] (0.25,0,-0.12) -- (0.75,0,-0.12); \node[lbl,below,zverm] at (0.6,0,-0.12) {$w_0=\mathtt e$};
  \draw[stp,zverm] (-0.12,0,0.75) -- (-0.12,0,0.25); \node[lbl,left,zverm] at (-0.12,0,0.5) {$w_{n-1}=\mathtt d$};
  \node[lbl,align=center] at (0.9,0,-0.95) {(a) start along $\mathtt e$: $w_0=\mathtt e<\mathtt u=-w_{n-1}$\\ satisfies \dmon4};
\end{scope}
\begin{scope}[xshift=5.0cm]
  \draw[edge] (0,0,0) -- (1,0,0); \draw[edge] (0,0,0) -- (0,0,1);
  \draw[edge, densely dashed] (1,0,0) .. controls (2.2,0.2,0.3) and (1.8,0.6,1.9) .. (0,0,1);
  \node[vtx] at (0,0,0) {}; \node[vtx] at (1,0,0) {}; \node[vtx] at (0,0,1) {};
  \node[lbl,below left] at (0,0,0) {$v_0=0$};
  \draw[stp,zverm] (-0.12,0,0.25) -- (-0.12,0,0.75); \node[lbl,left,zverm] at (-0.12,0,0.5) {$w_0=\mathtt u$};
  \draw[stp,zverm] (0.75,0,-0.12) -- (0.25,0,-0.12); \node[lbl,below,zverm] at (0.6,0,-0.12) {$w_{n-1}=\mathtt w$};
  \node[lbl,align=center] at (0.9,0,-0.95) {(b) the same polygon read backwards:\\ $w_0=\mathtt u>\mathtt e=-w_{n-1}$, fails \dmon4};
\end{scope}
\end{tikzpicture}}

\newcommand{\FigObligation}{%
\begin{tikzpicture}[scale=0.85]
  \draw[help lines, black!10] (-1.5,-0.5) grid (5.5,2.5);
  \draw[edge] (-1.5,1) -- (0,1) -- (0,2) -- (4,2) -- (4,1);
  \foreach \p in {(-1,1),(0,1),(0,2),(1,2),(2,2),(3,2),(4,2)} \node[vtx] at \p {};
  \node[circle,fill=zverm,inner sep=1.8pt] at (4,1) {};
  \node[lbl,right] at (4.05,1.1) {head $v_{i+1}$};
  \node[lbl,above] at (0,2.05) {$v_{j+1}$}; \node[lbl,below left] at (0,1) {$v_j$};
  \node[lbl,above] at (1,2.05) {$v_{j+2}$}; \node[lbl,above] at (2,2.05) {$v_{j+3}$}; \node[lbl,above] at (3,2.05) {$v_{j+4}$};
  \node[lbl,above] at (4,2.05) {$v_{j+5}$};
  \foreach \p in {(1,1),(2,1),(3,1)} \node[site] at \p {};
  \node[lbl,zverm,anchor=east] at (2.8,0.3) {sites $v_{j+t}-a$, $t=2,3,4$};
  \draw[edge, densely dashed, black!50] (4,1) -- (4,0) -- (3,0) -- (3,0.88);
  \node[lbl,black!60,right] at (4.05,0) {later};
  \node[lbl,left] at (-1.5,1) {$\cdots$};
  \node[lbl,left] at (0,1.5) {$a$}; \node[lbl,right] at (4,1.5) {$-a$};
\end{tikzpicture}}

\newcommand{\FigReach}{%
\begin{tikzpicture}[scale=0.62]
\begin{scope}
  \draw[help lines, black!10] (-0.5,-0.5) grid (6.5,4.5);
  \node[vtx] at (0,0) {}; \node[lbl,below right] at (0,0) {origin};
  \node[circle,fill=zverm,inner sep=1.8pt] at (1,4) {}; \node[lbl,above] at (1,4) {head};
  \node[site] at (5,2) {}; \node[lbl,right] at (5.1,2.2) {$s$};
  \draw[ghost,black!70] (1,4) -- (5,4) -- (5,2.1);
  \draw[ghost,black!70] (4.9,2) -- (0,2) -- (0,0.1);
  \node[lbl,align=center] at (3,-1.4) {(a) the walk head $\to s\to$ origin\\ must fit in the remaining steps};
\end{scope}
\begin{scope}[xshift=13.5cm,yshift=2cm,iso,scale=1.6]
  \foreach \d in {(1,0,0),(-1,0,0),(0,1,0),(0,-1,0),(0,0,1)} { \draw[thin,black!40] (0,0,0) -- \d; \node[vtx] at \d {}; }
  \draw[thin,black!40] (0,0,0) -- (0,0,-1); \node[free] at (0,0,-1) {};
  \node[site] at (0,0,0) {}; \node[lbl] at (0.3,0,-0.3) {$s$};
  \node[lbl,align=center] at (0,0,-2.2) {(b) five neighbours occupied, one free:\\ $s$ can be entered but not left};
\end{scope}
\end{tikzpicture}}

\newcommand{\FigSpan}{%
\begin{tikzpicture}[scale=0.8]
  \draw[thick,->] (-0.5,0) -- (9.3,0);
  \node[lbl,below] at (9.0,-0.15) {axis $q$};
  \foreach \x/\t in {1/$l$,3/$0$,5/$c$,8/$h$} { \draw (\x,0.1) -- (\x,-0.1); \node[lbl,below] at (\x,-0.12) {\t}; }
  \draw[zverm,thick,-{Stealth}] (5,0.35) -- (1,0.35) -- (1,0.6) -- (8,0.6) -- (8,0.85) -- (3,0.85);
  \fill[zverm] (5,0.35) circle (1.6pt);
  \node[lbl,zverm,anchor=west] at (9.6,0.6) {$l$ first: $a_1=(c-l)+(h-l)+h$};
  \draw[zblue,thick,-{Stealth}] (5,-0.8) -- (8,-0.8) -- (8,-1.05) -- (1,-1.05) -- (1,-1.3) -- (3,-1.3);
  \fill[zblue] (5,-0.8) circle (1.6pt);
  \node[lbl,zblue,anchor=west] at (9.6,-1.05) {$h$ first: $a_2=(h-c)+(h-l)-l$};
\end{tikzpicture}}

\title{The knot $5_2$ needs 36 steps on the cubic lattice}
\author{Chaitanya Chhabra\thanks{Co-first authors with equal contributions. The order of the two names
alternates from page to page: on every odd page it is Chhabra, Som, and on every even page Som, Chhabra.}
\and Srinjoy Som\footnotemark[1]}
\date{}

\begin{document}
\maketitle

\begin{abstract}
A knot can be built from unit sticks that lie along the edges of the cubic lattice $\Z^3$. The
least number of sticks it needs is its \emph{minimal lattice length}. Exact values have been reported
for only three knots: the trefoil needs 24 sticks, the figure-eight knot 30 and the cinquefoil $5_1$
34. We prove that the knot $5_2$ needs exactly 36.

The proof has three stages. (1) A \emph{normal form}: if a $5_2$ polygon with at most 34 sticks
existed, then one particular shortest one, chosen by pushing it as far down as possible, would satisfy
seven local conditions. We call these conditions the \emph{Dynamic Midwalk Obligation Neutralizer
tests}, DMON1--DMON7. (2) An \emph{exhaustive search}: a depth-first enumeration lists every closed
walk of length at most 34 that passes the DMON tests. The search prunes a partial walk only when a
proved lemma shows that no completion can pass them; we call this completeness statement the
\emph{PanDMONium theorem}. (3) \emph{Certificates}: each of the \NWords{} words returned has a
diagram whose Fox $7$-colourings are all constant, while every diagram of $5_2$ has 49 colourings.
As a by-product, the search gives a new computational proof that every non-trivial lattice knot needs at least 24 sticks, so that $\Len(3_1)=24$.

The mathematical steps are formalised in the Lean~4 proof assistant and checked by its kernel,
with no axioms beyond Lean's standard three. Two classical steps are proved in the text: the closure
of the knot class under the moves (also proved in Lean for the class of polygons $\Delta$-equivalent to
our 36-step polygon) and the invariance of colourings (Fox's theorem). The computation, \num{1358} closed Boolean terms
evaluated by the compiled verified program (about \NNodes{} search nodes), ran on GitHub's free
runners and agrees with a separate C\texttt{++} implementation of the same algorithm.
\end{abstract}

\tableofcontents

\section{Introduction}\label{sec:intro}

Take a knot and build it from unit sticks that lie along the edges of the cubic lattice: each stick
joins an integer point to a neighbouring integer point, and the sticks close up into a polygon that
does not touch itself. How few sticks are needed? This number, the \emph{minimal lattice length}
$\Len(K)$ of the knot type $K$, is one of the simplest measures of how complicated a knot is. It has
been studied since the 1990s, both in geometric knot theory and because lattice polygons are the
standard model of ring polymers in statistical physics~\cite{Diao93,Sch09,JvRR11}.

Upper bounds are easy in principle: exhibit a polygon. Simulated annealing and other stochastic
searches have produced short polygons for all knots with up to ten crossings~\cite{Sch09}.
Lower bounds are hard. Diao proved in 1993 that every non-trivial knot needs at least 24 sticks and
that the trefoil attains this~\cite{Diao93}. Scharein, Ishihara, Arsuaga, Diao, Shimokawa and
Vazquez reported that the figure-eight knot needs 30 sticks and the cinquefoil $5_1$ needs
34~\cite{Sch09}. For $5_2$, the second knot with five crossings, a 36-stick polygon is
known~\cite{Sch09,JvRR11}, but no matching lower bound had been proved.

\begin{theorem}[Main theorem]\label{thm:main}
$\Len(5_2)=36$.
\end{theorem}

\begin{figure}[t]
\centering
\includegraphics[width=\linewidth]{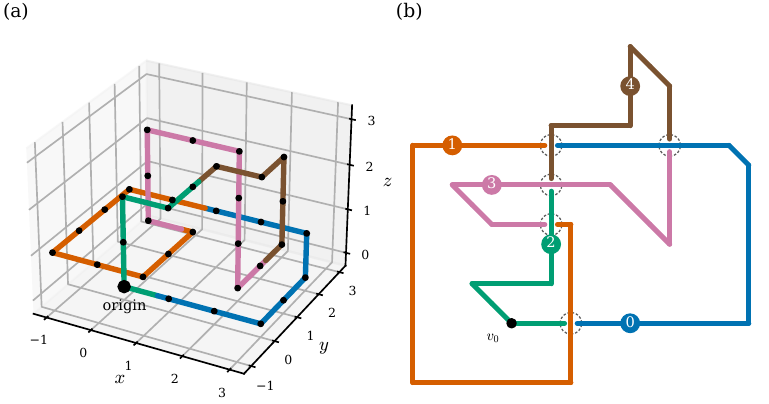}
\caption{(a) A 36-step lattice polygon $|w_{36}|$ of type $5_2$ (\cref{sec:upper}); the large dot
is the origin. (b) Its projection along the direction $D=(1,-1,4)$. The projection has five crossings
(circled). At each crossing the lower strand is drawn with a gap. The pieces between gaps are the
\emph{arcs} of the diagram; each arc is coloured, and labelled, by a number in $\Z/7$. The labels form
a Fox $7$-colouring (\cref{sec:colourings}) that is not constant. A diagram of any polygon returned by
our search has no such colouring, and this is how the search outputs are told apart from $5_2$. The
same colours are used on the polygon in (a).}
\label{fig:polygon}
\end{figure}

The upper bound is the polygon of \cref{fig:polygon}. The content of the theorem is the lower bound:
\emph{no lattice polygon with 34 or fewer steps is a $5_2$}. One cannot simply list all lattice
polygons of length 34: their number grows like $\mu^{n}$ with $\mu\approx4.684$~\cite{Ham61,Cli13},
which for $n=34$ is far too many. Instead we list only the candidates for one carefully chosen shortest
representative, and we rule out each candidate with a short algebraic certificate that anyone can
check. The proof has three stages.

\begin{enumerate}[leftmargin=*]
\item \textbf{A normal form} (\cref{sec:normal}). If $5_2$ had a polygon with at most 34 steps, then
a particular shortest one, chosen by pushing the polygon as far down as possible and then placing
it in a canonical position, would satisfy seven local conditions, the DMON tests
\dmon1--\dmon7. They follow from two kinds of square moves, which change a polygon without changing
its knot type.
\item \textbf{An exhaustive search} (\cref{sec:search}). A depth-first search lists every closed walk
of length at most 34 that passes \dmon1--\dmon7. It discards a partial walk only when a proved lemma
shows that no completion of it can pass them (the PanDMONium theorem, \cref{thm:pandmonium}). The
search visits about \NNodes{} partial walks and returns \NWords{} words.
\item \textbf{Certificates} (\cref{sec:colour}). For each returned word we give a regular diagram and
a matrix certificate showing that every Fox $7$-colouring of the diagram is constant. Every diagram of
$5_2$ has non-constant ones. So none of the words is a $5_2$.
\end{enumerate}

\paragraph{What Lean checks, what the paper proves, and what is computed.} This is a computer-assisted
proof with three kinds of ingredient. \Cref{sec:lean} lists every result with its Lean name.
\begin{enumerate}[label=(\roman*)]
\item \emph{Theorems checked by the Lean kernel}~\cite{Lean4}, with no axioms beyond Lean's standard three:
the normal-form theorem, the completeness of the search program that was run (the PanDMONium theorem), and
the soundness of the certificates. A follow-up Lean development proves two more results. First, the class of
polygons that are $\Delta$-equivalent to a lattice image of a fixed polygon is a knot class
(\cref{cor:knotclass}). Second, for our $36$-step polygon this class satisfies the topological hypothesis
\lsrc{lean/Len52/Statement.lean}{29}{\texttt{TopHyp}}: every regular diagram of a member has a non-constant Fox
$7$-colouring (\cref{sec:tophyp}). So in Lean, the lower bound for this class has the computation as its only
hypothesis.
\item \emph{Theorems proved in full in this paper:} that a $\Delta$-move preserves the knot type
(\cref{thm:deltamove}); that all regular diagrams of a knot have the same number of Fox $7$-colourings
(\cref{thm:fox}), which with \cref{lem:fiftytwo} proves \lsrc{lean/Len52/Statement.lean}{29}{\texttt{TopHyp}} for the
class of all polygons of type $5_2$ or $5_2^*$; and that our $36$-step polygon is the knot $5_2$ and our $24$-step polygon the
trefoil (\cref{sec:upper}). Where such a proof uses a textbook theorem, the theorem is quoted with its
reference, for example the Wirtinger presentation of the knot group in \cref{thm:fox}.
\item \emph{The computation:} \num{1358} closed Boolean terms, one for each part of the search. The compiled
verified program evaluated them (about \NNodes{} search nodes), and the output, the log of every part and the
script that re-checks all of them are in the repository (\cref{sec:lean}).
\end{enumerate}

\paragraph{Organisation.} \Cref{sec:prelim} gives the definitions. \Cref{sec:normal,sec:search,sec:colour}
are the three stages, and \cref{sec:upper} is the upper bound. \Cref{sec:lean} describes the
formalisation and the computation and lists every result with its Lean name, \cref{sec:cross} describes
the independent cross-checks, and \cref{sec:discussion} discusses open problems.

\section{Preliminaries}\label{sec:prelim}

\subsection{Lattice polygons}

The six unit vectors of $\Z^3$ are written $\word{e},\word{w},\word{n},\word{s},\word{u},\word{d}$
(east, west, north, south, up, down) for $\pm x$, $\pm y$, $\pm z$. For a letter $a$ we write $-a$ or
$\rev(a)$ for the opposite letter. Two letters are \emph{perpendicular} if they lie on different axes.

\begin{definition}
A \emph{word} $w=w_0w_1\cdots w_{n-1}$ in these letters describes the walk with vertices $v_0=0$ and
$v_{i+1}=v_i+w_i$. It is a \emph{polygon word} if $n\ge 4$, $v_n=0$, and $v_0,\dots,v_{n-1}$ are
pairwise distinct. Its \emph{polygon} $|w|$ is the union of the $n$ unit segments $[v_i,v_{i+1}]$
(indices mod $n$).
\end{definition}

Two distinct unit lattice segments meet in at most one common endpoint (if they are perpendicular, a
common point has integer coordinates on both axes, so it is an endpoint; parallel segments are
disjoint or collinear, and collinear unit segments between consecutive integers meet only at a shared
endpoint). In $|w|$, adjacent segments $[v_{i-1},v_i]$ and $[v_i,v_{i+1}]$ share exactly the point
$v_i$, and non-adjacent segments share no point, because the vertices are distinct. So $|w|$ is a
simple closed curve made of $n$ segments. A \emph{lattice polygon} is a simple closed curve that is the
union of finitely many unit lattice segments; since the curve is simple and closed, each endpoint of
a segment lies on exactly two of the segments. Every
lattice polygon is a translate of $|w|$ for some polygon word $w$: start at any vertex and read off the
steps.

\begin{lemma}[Parity; Lean: \lsrc{lean/Len52/NormalForm.lean}{21}{\texttt{isPolygon\_length\_even}}]\label{lem:parity}
Every polygon word has even length.
\end{lemma}
\begin{proof}
Since $v_n=v_0$, for each axis the number of positive steps equals the number of negative steps. So
the number of letters on each axis is even, and so is their total $n$.
\end{proof}

\subsection{Knots and \texorpdfstring{$\Delta$}{Delta}-moves}

A \emph{knot} is a simple closed curve in $\R^3$; all our knots are polygonal. Two knots $K$, $K'$ are
\emph{equivalent} (have the same \emph{knot type}) if there is an orientation-preserving homeomorphism
$h$ of $\R^3$ with $h(K)=K'$. The \emph{mirror image} $K^*$ of $K$ is its image under a reflection of
$\R^3$. The \emph{unknot} is the knot type of a round circle. The boundary of a unit square has this
type: the radial homeomorphism of the plane $z=0$ about the centre of the square that maps the circle
through the corners onto the square, crossed with the identity on $z$, is an orientation-preserving
homeomorphism of $\R^3$. A knot is \emph{non-trivial}, or \emph{knotted}, if it is not the unknot. The
mirror image of the unknot is the unknot: the reflection $(x,y,z)\mapsto(x,y,-z)$ maps the unit square
in the plane $z=0$ onto itself. We take knot types without orientation. For polygonal knots there is a simple, local way to
change a knot without changing its type.

\begin{figure}[t]
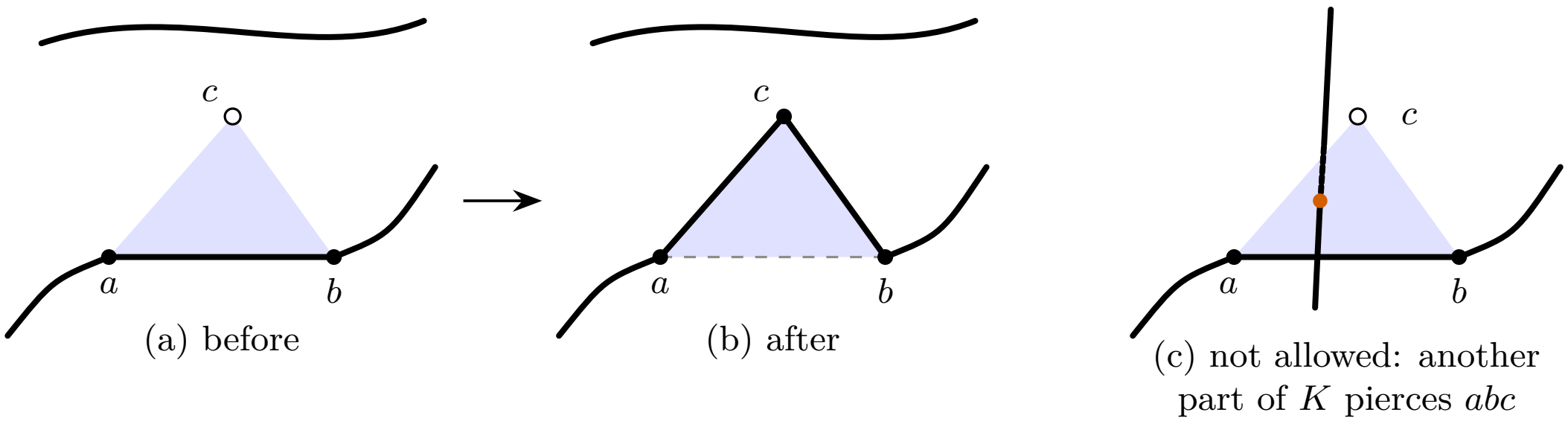

\centering
\FigDelta
\caption{A $\Delta$-move. (a) The shaded triangle $abc$ meets the knot only in the edge $[a,b]$;
the other strand passes beside it, not through it. (b) The edge $[a,b]$ is replaced by $[a,c]\cup[c,b]$.
(c) If another part of the knot pierces the triangle, the replacement is not a $\Delta$-move: it would
drag the edge through the other strand, which can change the knot type.}
\label{fig:delta}
\end{figure}

\begin{definition}[$\Delta$-move]\label{def:delta}
Let $K$ be a polygonal knot with an edge $[a,b]$, and let $c$ be a point not on the line $ab$. If the
closed triangle $\Delta=abc$ meets $K$ only in the edge $[a,b]$, then replacing $[a,b]$ by the two
edges $[a,c]\cup[c,b]$ is a \emph{$\Delta$-move}. The reverse replacement, allowed when $\Delta$ meets
$K$ only in $[a,c]\cup[c,b]$, is also a $\Delta$-move (\cref{fig:delta}).
\end{definition}

The intuition: slide the edge $[a,b]$ across the flat triangle onto the two other sides. Nothing is
in the way, so nothing is cut or passed through.

\begin{theorem}[$\Delta$-moves preserve the knot type; Reidemeister~\cite{Rei27}, see also~{\cite[Ch.~1]{BZ}}; Lean: \lsrc{lean44/Lean42/Delta.lean}{39}{\texttt{Lean42.DeltaMove}}, \lsrc{lean44/Lean42/Delta.lean}{51}{\texttt{Lean42.Equiv}}]\label{thm:deltamove}
If $K'$ is obtained from $K$ by a $\Delta$-move, then $K'$ is equivalent to $K$.
\end{theorem}
\begin{proof}
Say $K'$ replaces $[a,b]$ by $[a,c]\cup[c,b]$. (For the reverse move, from $K'$ to $K$: its hypothesis
$\Delta\cap K'=[a,c]\cup[c,b]$ implies $\Delta\cap K=[a,b]$, so the construction below applies to the pair
$K$, $K'$, and the inverse of the homeomorphism it builds carries $K'$ to $K$.) We
build a convex ball $B$ that contains the triangle, meets $K$ only in $[a,b]$, and has $a$ and $b$ on
its boundary; then we move $[a,b]$ to $[a,c]\cup[c,b]$ inside $B$ without moving $\partial B$.

\emph{The ball.} Let $P$ be the plane of $\Delta$, $m$ the midpoint of $[a,b]$, and $\nu$ a unit normal
of $P$. For small $\delta,\eta>0$ put $c^+=m+(1+\delta)(c-m)$ and $d=m-\delta(c-m)$. The quadrilateral
$Q=\operatorname{conv}\{a,d,b,c^+\}$ is convex, since its diagonals $[a,b]$ and $[d,c^+]$ cross at $m$.
Let $q$ be the midpoint of $[m,c]$, which lies in the relative interior of $Q$, and $e_\pm=q\pm\eta\nu$.
Let $B$ be the bipyramid $\operatorname{conv}(Q\cup\{e_+,e_-\})$. Every point of the relative interior of
$Q$ is an interior point of $B$; this includes the open segment $(a,b)$, the point $c$ and the open
segments $(a,c)$, $(c,b)$. The points $a$ and $b$ are corners of $B$.

\emph{$B$ meets $K$ only in $[a,b]$, for $\delta,\eta$ small.} Let $K_0$ be $K$ with the open edge
$(a,b)$ removed; it meets $\Delta$ only in $a$ and $b$. Choose $r>0$ less than half of every edge length
of $K$ and less than the distance from $a$ (and from $b$) to every edge of $K$ not containing it. Then
$K_0$ meets the ball of radius $r$ about $a$ in a single segment $[a,a+rt_a]$, where $t_a$ is the unit
direction of the other edge at $a$. The direction $t_a$ is not in the closed angle
$C_a=\{s(b-a)+s'(c-a):s,s'\ge0\}$: otherwise points $a+\varepsilon t_a$ with small $\varepsilon>0$ would
lie in $\Delta$ but not in $[a,b]$ (they are not on $[a,b]$, since two edges of a simple polygon do not
overlap). Since $C_a$ is closed, the angle $\theta$ between $t_a$ and $C_a$ is positive.

We now bound the directions of $B$ at $a$. Every point $x\in B$ is a convex combination of $a,d,b,c^+,e_+,e_-$,
so $x-a$ is a combination with non-negative coefficients of the five vectors $g_1=d-a$, $g_2=b-a$,
$g_3=c^+-a$, $g_4=e_+-a$, $g_5=e_--a$. Each $g_k$ is a vector of $C_a$ plus a small error: $d-a=(m-a)-\delta(c-m)$,
$c^+-a=(c-a)+\delta(c-m)$ and $e_\pm-a=(q-a)\pm\eta\nu$, where $m-a$, $c-a$, $q-a$ lie in $C_a$. So
$g_k=h_k+\epsilon_k$ with $h_k\in C_a$ and $|\epsilon_k|\le\varepsilon=\max(\delta|c-m|,\eta)$ (and $\epsilon_2=0$). With
$\ell=\min(|m-a|,|c-a|,|q-a|)$ we have $|g_k|\ge\ell-\varepsilon$, so $|\epsilon_k|\le\lambda|g_k|$ for
$\lambda=\varepsilon/(\ell-\varepsilon)$, which tends to $0$ with $\delta$ and $\eta$. The angle $bac$ is less than
$\pi$, so the unit vector $u$ along the bisector of $C_a$ satisfies $u\cdot h\ge\kappa_0|h|$ for all $h\in C_a$,
with $\kappa_0=\cos(\angle bac/2)>0$; hence $u\cdot g_k\ge(\kappa_0-2\lambda)|g_k|$. For a non-negative combination
$x-a=\sum\mu_kg_k$ this gives $|x-a|\ge u\cdot(x-a)\ge(\kappa_0-2\lambda)\sum\mu_k|g_k|$, while the distance from
$x-a$ to the convex cone $C_a$ is at most $|\sum\mu_k\epsilon_k|\le\lambda\sum\mu_k|g_k|$. So the sine of the angle
between $x-a$ and $C_a$ is at most $\lambda/(\kappa_0-2\lambda)$ (we always take $\delta,\eta$ so small that
$\varepsilon<\ell$ and $2\lambda<\kappa_0$; and this angle is less than $\pi/2$, because $u$ itself lies in $C_a$ and
$u\cdot(x-a)>0$). Replace $\theta$ by $\min(\theta,\pi/2)$, and choose $\delta,\eta$ so small that the bound is less
than $\sin\theta$. Then no point $a+st_a$ with $s>0$ lies in $B$, so $[a,a+rt_a]$ meets $B$ only in $a$. The
same holds at $b$, with $a$ and $b$ exchanged: replace $t_a$ by the direction $t_b$ of the other edge at
$b$, the angle $C_a$ by $C_b=\{s(a-b)+s'(c-b):s,s'\ge0\}$, the vectors $g_k$ by $d-b$, $a-b$, $c^+-b$,
$e_\pm-b$, and the bisector of $C_a$ by that of $C_b$ (the angle $abc$ is also less than $\pi$). The
estimates are word for word the same, so $[b,b+rt_b]$ meets $B$ only in $b$.

The rest of $K_0$, outside the two balls of radius $r$, is compact and disjoint from $\Delta$, so it has
positive distance $\rho$ from $\Delta$. Each of the six points $a,d,b,c^+,e_\pm$ lies within
$\varepsilon$ of $\Delta$, and the $\varepsilon$-neighbourhood of the convex set $\Delta$ is convex, so it
contains $B$. Choosing also $\varepsilon<\rho$ keeps this part of $K_0$ outside $B$. Hence $B\cap K=[a,b]$ and
$B\cap K'=[a,c]\cup[c,b]$.

\emph{The homeomorphism.} First define $f:Q\to Q$, fixing the boundary of $Q$. Split $Q$ by the
segments $[a,b]$ and $[d,c^+]$ into the four triangles $adm$, $dbm$, $bc^+m$, $c^+am$, and let $f$ be
the map that is affine on each of them, fixes $a,b,c^+,d$ and sends $m$ to $c$. The images are the
triangles $adc$, $dbc$, $bc^+c$, $c^+ac$, which again tile $Q$: the point $c$ lies on the same side of each
line $ad$, $db$, $bc^+$, $c^+a$ as $m$ (these are the four side lines of the convex quadrilateral $Q$,
and both $c$ and $m$ are interior points of $Q$), so each affine piece keeps its orientation and the four images fit together
along the segments $[a,c]$, $[c,b]$, $[d,c]$, $[c,c^+]$. So $f$ is a homeomorphism of $Q$ that is the
identity on $\partial Q$ and maps $[a,b]=[a,m]\cup[m,b]$ onto $[a,c]\cup[c,b]$. Extend $f$ to $B$ by
coning: every point of $B$ can be written as $(1-t)e_\pm+ty$ with $y\in Q$, $t\in[0,1]$, and we set
$h((1-t)e_\pm+ty)=(1-t)e_\pm+tf(y)$. The two formulas agree on $Q$ ($t=1$), and $h$ is the identity on
$\partial B$, which consists of the cones from $e_\pm$ over $\partial Q$. Finally extend $h$ by the
identity outside $B$. This is a homeomorphism of $\R^3$ with $h(K)=K'$, and it is
orientation-preserving because it is the identity on an open set.
\end{proof}

Reidemeister used $\Delta$-moves to found knot theory combinatorially, first in a short paper~\cite{Rei27} and then in his book~\cite{Rei32}. The converse
(equivalent polygonal knots are related by finitely many $\Delta$-moves) also holds; it needs
approximation results for homeomorphisms~\cite[Ch.~1]{BZ},~\cite[Chs.~33--36]{Moi77}. The proof of
\cref{thm:main} in the text never uses it. It is used only to read the Lean theorem of \cref{sec:tophyp},
which is about $\Delta$-equivalence, as a statement about knot types.

\begin{definition}
$\Len(K)$ is the least $n$ such that some lattice polygon with $n$ edges has knot type $K$.
\end{definition}

A reflection of $\Z^3$ (for example $(x,y,z)\mapsto(-x,y,z)$) maps lattice polygons to lattice
polygons with the same number of edges and maps a knot to its mirror image. So $\Len(K^*)=\Len(K)$.

\subsection{Diagrams}\label{sec:diagrams}

A linear projection of a knot onto a plane is \emph{regular} if the image has only finitely many
multiple points, all of them transverse double points, and no vertex is mapped onto a double point.
A double point is a \emph{crossing}. At each crossing one strand, the \emph{over-strand}, is nearer the
viewer. If we cut the image at every \emph{under-passage}, the pieces are the \emph{arcs} of the
diagram. So at every crossing three arcs meet: the over-arc, the incoming under-arc and the outgoing
under-arc (two of them may coincide). We use orientations only to name ``incoming'' and ``outgoing''.

A \emph{PD code} (planar diagram code) describes an oriented diagram with $c$ crossings. Cut the knot at
the $2c$ passages through crossings (over and under); the resulting pieces are the \emph{edges},
numbered $1,\dots,2c$ along the orientation. Each crossing is written $X[i,j,k,l]$: the four edge ends
at the crossing in counter-clockwise order, starting with the incoming edge of the under-strand. So $i$
and $k$ are the under-strand (in and out) and $j$, $l$ are the over-strand. For the diagram of a lattice polygon we orient the knot along its word and
number the edges starting at $v_0$: edge $1$ is the piece that begins at the first passage after $v_0$,
so the piece through $v_0$ is edge $2c$. Renumbering the edges by a cyclic shift, or reversing the
orientation, gives another PD code of the same diagram (a \emph{relabelling}). Switching a
crossing makes the old over-strand the new under-strand. The over-strand passes through the crossing
from one edge to the next, so its incoming edge is the one of $j$, $l$ whose label is one less than the
other (mod $2c$). The switched crossing starts with that edge and keeps the counter-clockwise order:
$X[i,j,k,l]$ becomes $X[j,k,l,i]$ if $l\equiv j+1$, and $X[l,i,j,k]$ if $j\equiv l+1$.

\subsection{Fox colourings}\label{sec:colourings}

\begin{definition}[Fox~\cite{Fox62}; see also~\cite{Prz98},~{\cite[\S\S3.2--3.3]{Liv93}}]\label{def:fox}
Let $p\ge3$ be an odd number. A \emph{Fox $p$-colouring} of a diagram assigns to each arc an element of
$\Z/p$ so that at every crossing
\[ 2\cdot(\text{over-arc}) \equiv (\text{incoming under-arc}) + (\text{outgoing under-arc}) \pmod p. \]
\end{definition}

\begin{figure}[t]
\centering
\includegraphics[width=0.82\linewidth]{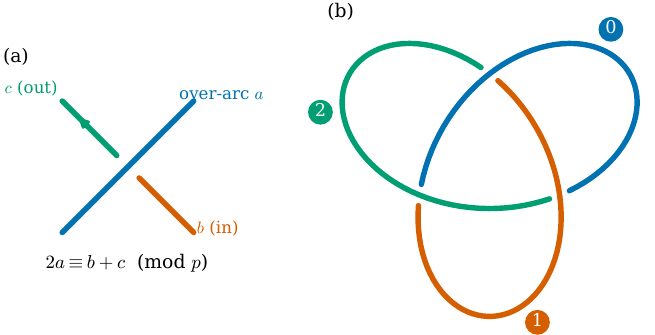}
\caption{(a) The colouring rule at a crossing: twice the colour of the over-arc equals the sum of the
colours of the two under-arcs, mod $p$. (b) A Fox $3$-colouring of the trefoil with colours
$0,1,2$. At every crossing the three colours are $0,1,2$ in some order, and $2a\equiv b+c\pmod 3$
holds because $0+1+2\equiv 0$ and so $b+c\equiv -a\equiv 2a$. The constant colourings ($0,0,0$ etc.)
also satisfy the rule; the trefoil diagram has $9$ colourings in all.}
\label{fig:trefoil}
\end{figure}

\Cref{fig:trefoil} shows the rule and an example. Two facts make colourings useful.

\begin{enumerate}[leftmargin=*]
\item \emph{Constant colourings always exist.} If every arc has the colour $a$, then at every crossing
$2a\equiv a+a$. So every diagram has at least $p$ colourings.
\item \emph{The number of colourings depends only on the knot type}, and it is the same for $K$ and
$K^*$~\cite{Fox62,Prz98},~\cite[\S3.3]{Liv93}. We prove this for $p=7$ in \cref{thm:fox}, the only case we need;
the same proof works for every odd prime $p$.
\end{enumerate}

So a non-constant colouring in one diagram of $K$ proves that $K$ is knotted, and that $K$ differs
from every knot whose diagrams have only constant colourings. For an odd prime $p$, a knot has a
non-constant $p$-colouring exactly when $p$ divides its determinant~\cite[\S\S3.3--3.4]{Liv93} (we quote this
only to explain the choice $p=7$; the proof does not use it). The
determinants of $3_1,4_1,5_1,5_2$ are $3,5,5,7$. This is why $p=7$ separates $5_2$ from all other knots
with at most five crossings: the standard diagram of $5_2$ has $49$ colourings (\cref{lem:fiftytwo}), while the
unknot, the trefoil, the figure-eight knot and $5_1$ have only the $7$ constant ones.

\section{Stage one: a normal form for a shortest polygon}\label{sec:normal}

In this section $T$ is a \emph{knot class}: a set of words that behaves like ``the words of a given knot
type, up to mirror image''. Precisely, $T$ is a knot class (Lean: \lsrc{lean/Len52/Spec.lean}{147}{\texttt{KnotClass}}) if the following hold; the
moves in (K2)--(K6) are defined in \cref{lem:flip,lem:uturn,lem:rigid} below, and the definition is used
only after them.
\begin{enumerate}[label=(K\arabic*)]
\item every member of $T$ is a polygon word;
\item $T$ is closed under rotation of the word (\cref{lem:rigid}(a));
\item $T$ is closed under reversal of the word (\cref{lem:rigid}(b));
\item $T$ is closed under the $48$ lattice symmetries (\cref{lem:rigid}(c));
\item $T$ is closed under the corner flips allowed by \cref{lem:flip};
\item $T$ is closed under the U-turn removals allowed by \cref{lem:uturn}.
\end{enumerate}
\Cref{cor:knotclass} below shows that the main example is a knot class:
\[ T_{5_2}=\{w : w \text{ is a polygon word and } |w| \text{ has knot type } 5_2 \text{ or } 5_2^*\}. \]
We assume that $T$ is not empty, and we show that it then contains a word that
passes seven local tests. The tools are two moves across a unit square.

\subsection{Square moves}

A moment's thought reveals the one fact about squares that we need: \emph{a closed unit lattice segment
meets a closed unit lattice square in nothing, in a corner of the square, or in a whole side of it.}

\begin{figure}[t]
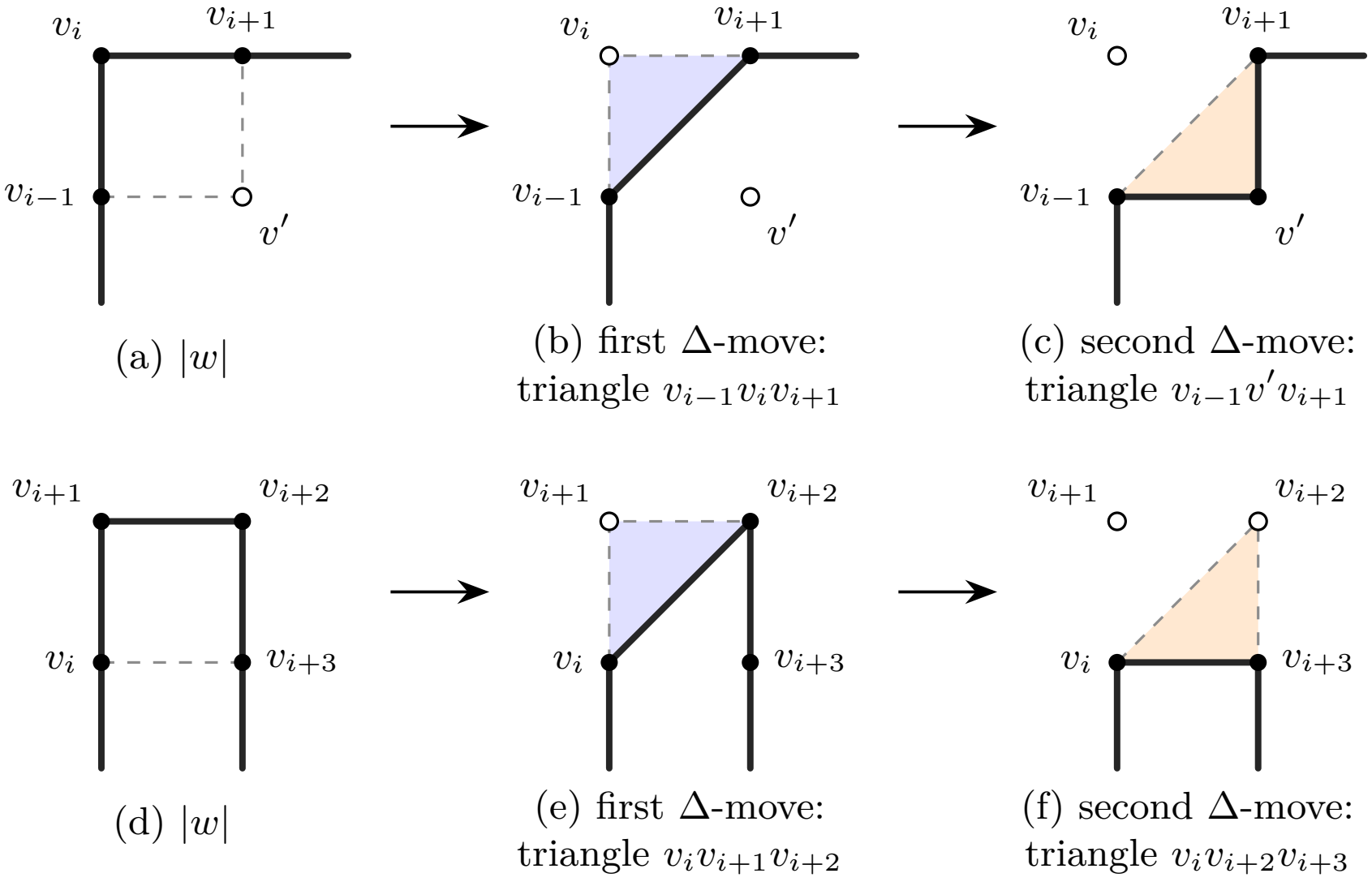

\centering
\FigFlipDelta
\caption{Top row: a corner flip (\cref{lem:flip}) is two $\Delta$-moves across the two halves of the
unit square $v_{i-1}v_iv_{i+1}v'$. Bottom row: a U-turn removal (\cref{lem:uturn}) is two
$\Delta$-moves across the two halves of the square $v_iv_{i+1}v_{i+2}v_{i+3}$. Filled dots are
vertices, open dots are lattice points that are not vertices. The other edges at $v_{i-1}$ and
$v_{i+1}$ (resp.\ $v_i$ and $v_{i+3}$) may point in any direction out of the square.}
\label{fig:flipdelta}
\end{figure}

\begin{lemma}[Corner flip]\label{lem:flip}
Let $w$ be a polygon word and $1\le i<n$ with $w_{i-1}\perp w_i$. Put $v'=v_{i-1}+w_i$ and suppose that
$v'$ is not a vertex of $w$. Let $w'$ be $w$ with the letters $i-1$ and $i$ exchanged. Then $w'$ is a
polygon word with the same length and the same letters, its vertices are those of $w$ with $v_i$
replaced by $v'$, and $|w'|$ has the same knot type as $|w|$.
\end{lemma}
\begin{proof}
The walk of $w'$ agrees with that of $w$ up to $v_{i-1}$. It then goes to $v_{i-1}+w_i=v'$, then to
$v'+w_{i-1}=v_{i-1}+w_i+w_{i-1}=v_{i+1}$, and agrees with $w$ afterwards. Its vertices are distinct
because $v'$ is new. Let $Q$ be the unit square with corners $v_{i-1},v_i,v_{i+1},v'$
(\cref{fig:flipdelta}a). By the fact above, every edge of $|w|$ meets $Q$ in nothing, a corner or
a side. A side of $Q$ through $v'$ is not an edge of $|w|$, since $v'$ is not a vertex. So the only
edges of $|w|$ that contain a side of $Q$ are $[v_{i-1},v_i]$ and $[v_i,v_{i+1}]$. Every other edge
meets $Q$ at most in a corner, and that corner is $v_{i-1}$ or $v_{i+1}$ (the vertex $v_i$ has only the
two edges above). Now make two $\Delta$-moves.
\begin{enumerate}
\item The triangle $v_{i-1}v_iv_{i+1}$ (half of $Q$) meets $|w|$ exactly in the two edges at $v_i$. Replace
them by the diagonal $[v_{i-1},v_{i+1}]$ (\cref{fig:flipdelta}b).
\item The other half, the triangle $v_{i-1}v'v_{i+1}$, meets the new knot only in the diagonal (the
other edges touch $Q$ only at $v_{i-1}$ and $v_{i+1}$). Replace the diagonal by
$[v_{i-1},v']\cup[v',v_{i+1}]$ (\cref{fig:flipdelta}c).
\end{enumerate}
The result is $|w'|$. By \cref{thm:deltamove} it has the same knot type as $|w|$.
\end{proof}

\begin{lemma}[U-turn removal]\label{lem:uturn}
Let $w$ be a polygon word with $n\ge6$ and $i+3\le n$, such that $w_i=a$, $w_{i+1}=b$, $w_{i+2}=-a$
with $a\perp b$. Let $w'$ be $w$ with these three letters replaced by the single letter $b$. Then $w'$
is a polygon word of length $n-2$ and $|w'|$ has the same knot type as $|w|$.
\end{lemma}
\begin{proof}
The vertices of $w'$ are those of $w$ with $v_{i+1}$ and $v_{i+2}$ deleted; this is a walk because
$v_{i+3}=v_i+a+b-a=v_i+b$. They are distinct, and $n-2\ge4$. Let $Q$ be the square with corners
$v_i,v_{i+1},v_{i+2},v_{i+3}$, all of them vertices of $|w|$ (\cref{fig:flipdelta}d). Three of its
sides are edges of $|w|$. The fourth side $[v_i,v_{i+3}]$ is not an edge of $|w|$: the edges at $v_i$ are
$[v_{i-1},v_i]$ and $[v_i,v_{i+1}]$, and $v_{i+3}=v_{i-1}$ would mean the polygon has only the four
vertices $v_i,\dots,v_{i+3}$, so $n=4$. By the fact above, every other edge meets $Q$ at most in a
corner, and only at $v_i$ or $v_{i+3}$ (the vertices $v_{i+1},v_{i+2}$ have no other edges). Two
$\Delta$-moves, each in the reverse form of the definition (two edges with a common endpoint become
one edge).
\begin{enumerate}
\item The triangle $\Delta_1=v_iv_{i+1}v_{i+2}$ turns $[v_i,v_{i+1}]\cup[v_{i+1},v_{i+2}]$ into the
diagonal $[v_i,v_{i+2}]$ (\cref{fig:flipdelta}e). It meets $|w|$ only in these two edges: the side
$[v_{i+2},v_{i+3}]$ meets $\Delta_1$ only in $v_{i+2}$, because $v_{i+3}$ is the corner of $Q$ opposite to
$v_{i+1}$ and is not in $\Delta_1$; every other edge meets $Q$ at most in $v_i$ or $v_{i+3}$, so it meets
$\Delta_1$ at most in $v_i$. Both points lie on the two replaced edges.
\item The triangle $\Delta_2=v_iv_{i+2}v_{i+3}$ turns $[v_i,v_{i+2}]\cup[v_{i+2},v_{i+3}]$ into
$[v_i,v_{i+3}]$ (\cref{fig:flipdelta}f). The current knot consists of these two segments and the edges
of $|w|$ other than the three sides of $Q$; each of those meets $Q$ at most in $v_i$ or $v_{i+3}$, and
both points lie on the two replaced segments. So $\Delta_2$ meets the current knot only in the
replaced segments.
\end{enumerate}
The result is $|w'|$, and by \cref{thm:deltamove} it has the same knot type as $|w|$.
\end{proof}

\begin{lemma}[Rigid motions]\label{lem:rigid}
Let $w$ be a polygon word.
\begin{enumerate}[label=(\alph*)]
\item The word $w_1\cdots w_{n-1}w_0$ (\emph{rotation}) has polygon $|w|-v_1$, a translate of $|w|$.
\item The word $\rev(w_{n-1})\cdots\rev(w_0)$ (\emph{reversal}) has polygon $|w|$, traversed backwards.
\item If $f$ is a permutation of the six letters with $f(-a)=-f(a)$, then $f$ is induced by a signed
permutation matrix $M$, and the word $f(w_0)\cdots f(w_{n-1})$ has polygon $M|w|$.
\end{enumerate}
Translations and the maps $M$ with $\det M=1$ (rotations) do not change the knot type; the maps $M$
with $\det M=-1$ replace it by the mirror image.
\end{lemma}
\begin{proof}
(a) and (b) follow from the definition of the vertices: the rotated word visits $v_1-v_1,v_2-v_1,\dots$,
and the reversed word visits $v_0,v_{n-1},\dots,v_1$. (c) $f$ permutes the three axes and possibly flips
signs; $M$ is the matrix that does the same, and the vertices of $f(w)$ are $Mv_i$ by induction. A
translation, and an orthogonal map with $\det M=1$ (a rotation), is an orientation-preserving
homeomorphism of $\R^3$, so it keeps the knot type. If $\det M=-1$, let $S(x,y,z)=(-x,y,z)$, a
reflection, which maps a knot to its mirror image by definition. Then $M=(MS)S$, and $MS$ is orthogonal
with determinant $1$, a rotation. So $M|w|$ is a rotation of the mirror image $S|w|$ and has the type
of $|w|^*$.
\end{proof}

\begin{corollary}[Closure properties; Lean: \lsrc{lean/Len52/Spec.lean}{147}{\texttt{KnotClass}}]\label{cor:knotclass}
The set $T_{5_2}$ is a knot class: it satisfies (K1)--(K6).
\end{corollary}
\begin{proof}
Rotation and reversal of the word give the same polygon, traversed from another vertex or in the other
direction (\cref{lem:rigid}(a),(b)), so the knot type does not change. A corner flip or a U-turn
removal keeps the knot type (\cref{lem:flip,lem:uturn}). A lattice symmetry keeps the knot type or
replaces it by its mirror image (\cref{lem:rigid}(c)), and $\{5_2,5_2^*\}$ is closed under mirror
image. In each case the result is again a polygon word whose polygon has type $5_2$ or $5_2^*$.
\end{proof}

In a follow-up Lean development, the theorem \lsrc{lean44/Lean42/Knot.lean}{93}{\texttt{Lean42.knotClass}} proves the conditions
(K1)--(K6) of \cref{cor:knotclass}, for the same definition of \lsrc{lean/Len52/Spec.lean}{147}{\texttt{KnotClass}} (the file
\lfile{lean44/Lean42/Spec.lean}{\texttt{Lean42/Spec.lean}} is \lfile{lean/Len52/Spec.lean}{\texttt{Len52/Spec.lean}} with the namespace renamed), for the class of words
whose polygon is $\Delta$-equivalent to the image of a fixed polygon $P$ under a lattice symmetry. The
moves are given explicitly as $\Delta$-moves (\lsrc{lean44/Lean42/Delta.lean}{39}{\texttt{Lean42.DeltaMove}}, \lsrc{lean44/Lean42/Delta.lean}{51}{\texttt{Lean42.Equiv}}; the corner flip
and the U-turn removal are two $\Delta$-moves each, \lsrc{lean44/Lean42/Moves.lean}{31}{\texttt{Lean42.flip\_equiv}}, \lsrc{lean44/Lean42/Moves.lean}{146}{\texttt{Lean42.uturn\_equiv}}).
For $P=|w_{36}|$ this class is contained in $T_{5_2}$, by \cref{thm:deltamove} and \cref{lem:rigid}(c), and it
contains $P$ and its mirror image. It equals $T_{5_2}$ by the converse of \cref{thm:deltamove} quoted after its
proof; the proof of \cref{thm:main} does not use this, since it applies \cref{cor:knotclass} to $T_{5_2}$
itself. The two developments are separate Lean projects, so the link between them is the identity of the two
definitions of \lean{KnotClass}, not a single kernel term.

The same holds for $T_{\neq0}=\{w:|w|$ is a non-trivial knot$\}$, which we use in \cref{cor:trefoil}:
the proof above only uses that the set of knot types $\{5_2,5_2^*\}$ is closed under mirror image, and
the set of non-trivial knot types is too (the mirror image of the unknot is the unknot, so the mirror
image of a non-trivial knot is non-trivial). Everything in the rest of this section uses only these closure properties.

\subsection{Pushing the polygon down: the potentials \texorpdfstring{$\psiZ$ and $\psiY$}{psi\_Z and psi\_Y}}

Among the shortest words in $T$ we want to pick one that is as low as possible, as if gravity pulled
the polygon towards $-z$, and then, with height as a tie-breaker, towards $-y$. To make ``as low as
possible'' precise we use a number that measures how high a polygon sits.

\begin{definition}[Potentials]\label{def:psi}
For a polygon word $w$ with vertices $v_0,\dots,v_{n-1}$, write $z(v)$ and $y(v)$ for the $z$- and
$y$-coordinates of a point $v$, and let
\[ z_{\min}=\min_{0\le i<n} z(v_i), \qquad y_{\min}=\min_{0\le i<n} y(v_i). \]
The \emph{height potential} and the \emph{depth potential} of $w$ are
\[ \psiZ(w)=\sum_{i=0}^{n-1}\bigl(z(v_i)-z_{\min}\bigr), \qquad \psiY(w)=\sum_{i=0}^{n-1}\bigl(y(v_i)-y_{\min}\bigr). \]
\end{definition}

\begin{figure}[t]
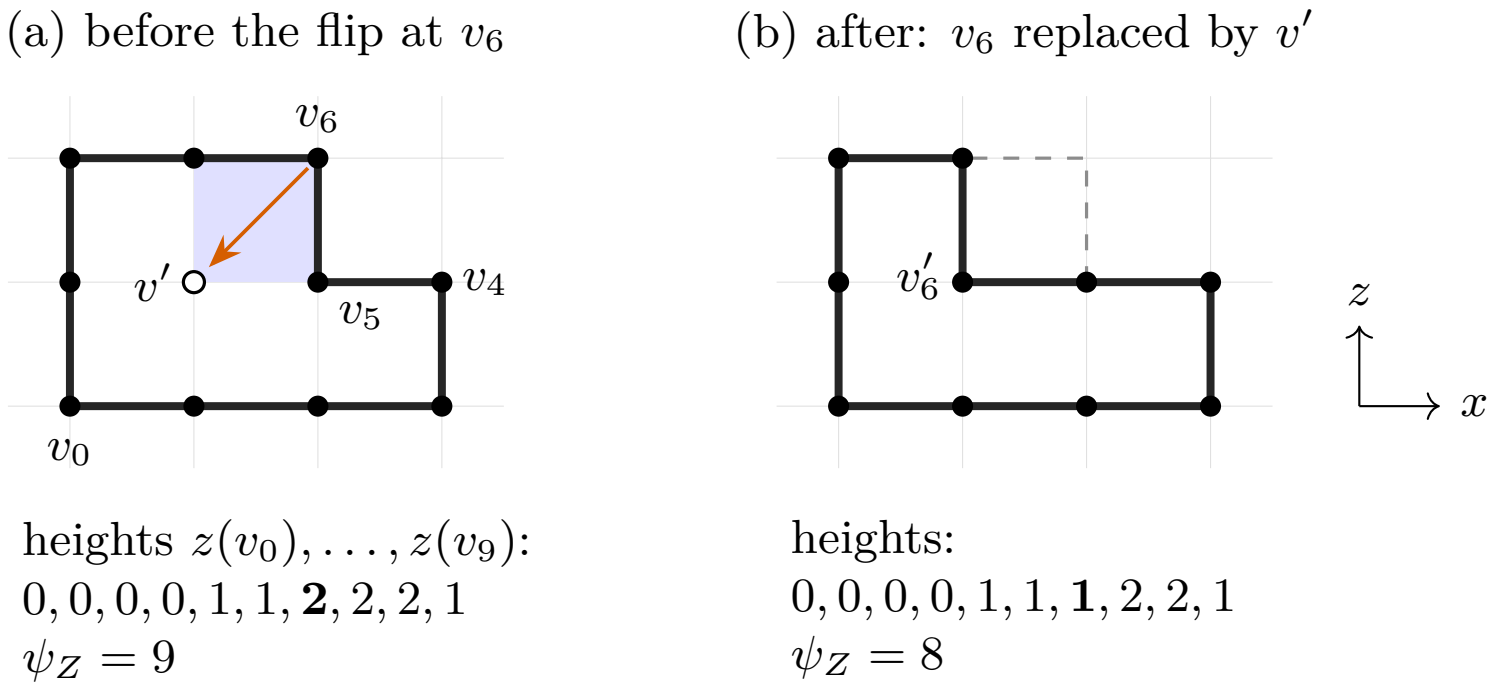

\centering
\FigPsi
\caption{The height potential, and how a corner flip lowers it. The polygon
$\word{eeeuwuwwdd}$ is drawn in the $xz$-plane so that every vertex can be seen; the computation is
the same for a polygon in space. (a) The vertex heights above the floor $z_{\min}=0$ add up to
$\psiZ=9$. At $v_6$ the polygon goes \emph{up, then horizontally}. The fourth corner $v'$ of the
shaded square is not a vertex, so the corner flip at $v_6$ is allowed. (b) After the flip, $v_6$ is
replaced by $v'$, one unit lower, and $\psiZ$ drops to $8$.}
\label{fig:psi}
\end{figure}

Each term $z(v_i)-z_{\min}$ is the height of the vertex $v_i$ above the lowest level of the polygon.
So $\psiZ$ is the total height of all vertices above the floor, a whole number $\ge0$; think of it as
the potential energy of $n$ equal weights placed at the vertices. Subtracting $z_{\min}$ makes $\psiZ$
independent of where the polygon sits: a translation changes every $z(v_i)$ and $z_{\min}$ by the same
amount. $\psiY$ is the same with $y$ in place of $z$. \Cref{fig:psi} computes $\psiZ$ for a small
example. For instance, the lattice points $0,1,\dots,n$ of a vertical segment $[0,n]$ have potential
$0+1+\dots+n=n(n+1)/2$.

Other quantities could be called potentials, and comparing them shows why we use this one. The sum
$\sum_i 1=n$ counts vertices and does not see height at all. The sum $\sum_i z(v_i)$, without
$z_{\min}$, changes when the polygon is translated, and rotating the word translates it. The sum
$\sum_i(z(v_i)-z_{\min})^2$ would also work, since lowering a vertex from height $h\ge1$ to $h-1$ lowers it by
$2h-1\ge1$; but with $\psiZ$ every downward flip lowers the potential by exactly $1$, which keeps the
bookkeeping in \cref{lem:corner} simple.

\begin{lemma}[Invariance of the potentials]\label{lem:psiinv}
Rotation and reversal of the word (\cref{lem:rigid}a,b) do not change $\psiZ$ or $\psiY$, and they do not
change the letter counts.
\end{lemma}
\begin{proof}
Rotation translates the vertex set by $-v_1$, and the potentials are translation-invariant. Reversal
visits the same vertex set. Both moves keep the multiset of letters up to replacing $a$ by $-a$, so the
number of letters on each axis is unchanged.
\end{proof}

\subsection{The choice of the polygon}\label{sec:choice}

Let $T$ be a knot class that contains a word of length at most
34. We choose a word $w\in T$ in four steps.

\begin{enumerate}[label=\textbf{Step \arabic*.},leftmargin=*]
\item \emph{Shortest.} Let $m$ be the least length of a word in $T$. Then $m$ is even
(\cref{lem:parity}).
\item \emph{Sorted axes.} Let $\#_x(w),\#_y(w),\#_z(w)$ be the numbers of letters of $w$ on each axis.
Take any word $u\in T$ of length $m$. A permutation of the axes (a lattice symmetry, \cref{lem:rigid}c)
sorts its counts so that $\#_z\le\#_y\le\#_x$, and keeps it in $T$. Let $W$ be the set of words in $T$
of length $m$ with $\#_z\le\#_y\le\#_x$. It is not empty.
\item \emph{Pushed down.} Let $w^*\in W$ have the least $\psiZ$ among the words of $W$, and among those,
the least $\psiY$.
\item \emph{Canonical position.} Rotate $w^*$ (\cref{lem:rigid}a, repeatedly) so that $v_0$ is the
vertex that is least in the order ``first by $z$, then by $y$, then by $x$''. Then, if $w_0$ is larger
than $-w_{n-1}$ in the order $\word{e}<\word{w}<\word{n}<\word{s}<\word{u}<\word{d}$, replace the word by
its reversal. Call the result $w$.
\end{enumerate}

By \cref{lem:psiinv}, Step~4 keeps the word in $W$ with the same $\psiZ$ and $\psiY$. So $w$ is also a
minimiser in Step~3. The next two lemmas show what this choice forces.

\subsection{Curtains}

A U-turn $a,b,-a$ can always be removed (\cref{lem:uturn}), so a shortest word has none. A curtain is a
stretched U-turn: a few corner flips turn it into a U-turn, as long as the points behind it are free.
So a shortest word cannot have a curtain with all those points free.

\begin{definition}[Curtain]
A \emph{curtain} in a polygon word is a stretch of $k+2$ cyclically consecutive letters, $1\le k\le
n-2$, of the form $a,s_1,\dots,s_k,-a$, where $s_1,\dots,s_k$ are perpendicular to $a$. If the stretch
starts at letter $i$, its \emph{interior points} are $v_{i+j}-a$ for $2\le j\le k$ (indices mod $n$).
\end{definition}
For $k=1$ the curtain is a U-turn and has no interior points, so the condition ``some interior point is
a vertex'' (\dmon6 below) cannot hold: \dmon6 forbids every U-turn.

\begin{figure}[t]
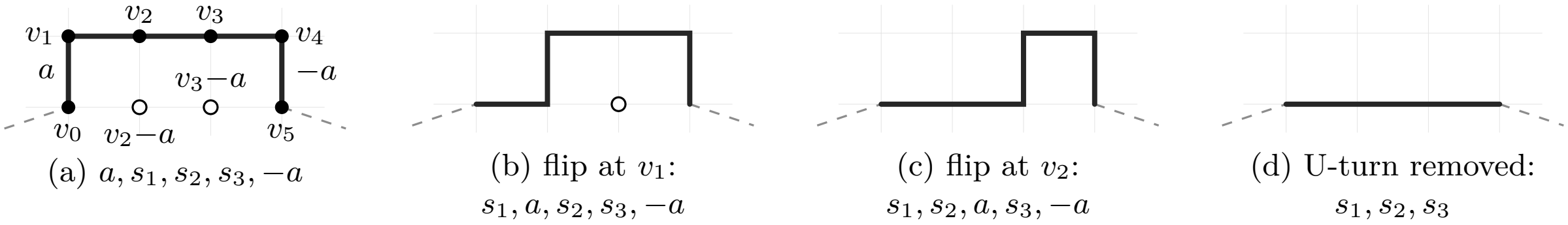

\centering
\FigCurtain
\caption{The curtain lemma for $k=3$, seen from the side, with $a=\word{u}$ and $s_1=s_2=s_3=\word{e}$
(in general the $s_j$ may turn, and the argument is the same). (a) The interior points $v_2-a$ and
$v_3-a$ (open dots) are assumed not to be vertices. (b), (c) Two corner flips slide the step $a$ to
the right, one position at a time; each flip is allowed because the point it uses is an open dot.
(d) The letters $a,s_3,-a$ now form a U-turn, and removing it shortens the polygon by two.}
\label{fig:curtain}
\end{figure}

So a curtain goes one step in direction $a$, wanders $k$ steps sideways, and comes back with $-a$. Its
interior points lie one step ``behind'' the sideways stretch, as in \cref{fig:curtain}a.

\begin{lemma}[Curtain lemma; \dmon6]\label{lem:curtain}
If $m\ge6$, then in every word of $T$ of length $m$, every curtain has an interior point that is a
vertex.
\end{lemma}
\begin{proof}
Suppose a curtain $a,s_1,\dots,s_k,-a$ has no interior point among the vertices. Rotate the word so
that the curtain starts at letter $0$ (this translates all vertices by the same vector, so the
assumption still holds, and the word stays in $T$). Now the vertices are $v_0$, $v_1=v_0+a$,
$v_{j+1}=v_j+s_j$ for $1\le j\le k$, and $v_{k+2}=v_{k+1}-a$. For $k=1$ the letters $a,s_1,-a$ are a
U-turn, and \cref{lem:uturn} gives a word in $T$ of length $m-2$. For $k\ge2$, do $k-1$ corner flips,
at the vertices $1,2,\dots,k-1$ in this order (\cref{fig:curtain}). We claim that before flip number
$t+1$ ($0\le t\le k-2$) the walk is
\[ v_0,\ v_2-a,\ v_3-a,\ \dots,\ v_{t+1}-a,\ v_{t+1},\ v_{t+2},\ \dots \]
with letters $s_1,\dots,s_t,a,s_{t+1},\dots$. This holds for $t=0$. Flip number $t+1$ is at the vertex
$v_{t+1}$, whose two letters are $a$ and $s_{t+1}$, which are perpendicular. Its neighbours are
$v_{t+1}-a$ and $v_{t+2}$, so the new point is $v_{t+1}-a+s_{t+1}=v_{t+2}-a$. This point is not a vertex
of the current word: it is not an original vertex, by assumption ($2\le t+2\le k$), and it is not one
of the new points $v_j-a$ with $j\le t+1$, because the $v_j$ are distinct. So the flip is allowed
(\cref{lem:flip}), the word stays in $T$, and the claim holds for $t+1$. After the $k-1$ flips the
letters in positions $k-1,k,k+1$ are $a,s_k,-a$ with $a\perp s_k$. Since $m\ge6$, \cref{lem:uturn}
removes this U-turn and gives a word in $T$ of length $m-2$. This contradicts the minimality of $m$.
\end{proof}

\subsection{Corners}

\begin{figure}[t]
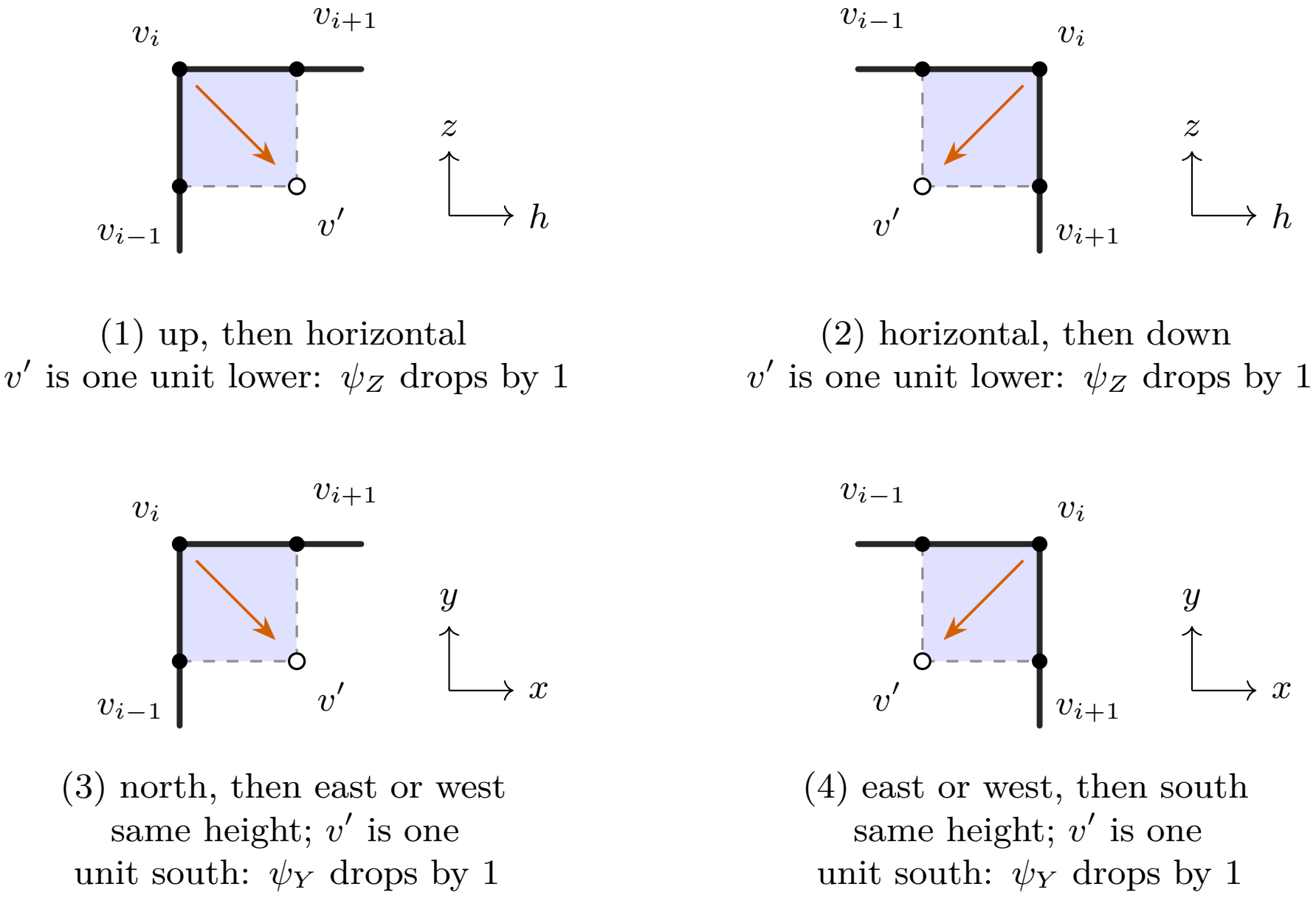

\centering
\FigCorners
\caption{The four corner patterns of \dmon7. In each panel the polygon arrives at $v_i$ from $v_{i-1}$
and leaves towards $v_{i+1}$; the open dot is $v'$, the fourth corner of the shaded square; the arrow
shows where a flip would move $v_i$. In (1) and (2), $h$ is any horizontal direction
($\word{e},\word{w},\word{n},\word{s}$) and the panel shows the vertical plane through $h$ and $z$. In
(3) and (4) the panel is a top view, and both steps are horizontal. The four remaining patterns
(down then horizontal; horizontal then up; south then east or west; east or west then north) move
$v_i$ up or north, so they never lower a potential, and we do not use them.}
\label{fig:corners}
\end{figure}

A corner flip at $v_i$ replaces $v_i$ by $v'=v_{i-1}+v_{i+1}-v_i$, the fourth corner of the square
spanned by the two edges at $v_i$. Whether this moves $v_i$ down, up or sideways depends only on the
two letters $p=w_{i-1}$ and $q=w_i$. \Cref{fig:corners} shows the four patterns in which the flip moves
$v_i$ down, or keeps its height and moves it south.

\begin{lemma}[Corner lemma; \dmon7]\label{lem:corner}
Let $w$ be the word chosen in \cref{sec:choice}, let $1\le i<n$, and put $p=w_{i-1}$, $q=w_i$. In each
of the following four cases, the point $v'=v_{i-1}+q$ is a vertex of $w$.
\begin{enumerate}[label=(\arabic*)]
\item $p=\word{u}$ and $q$ is horizontal ($\word{e},\word{w},\word{n}$ or $\word{s}$): up, then horizontal.
\item $p$ is horizontal and $q=\word{d}$: horizontal, then down.
\item $p=\word{n}$ and $q\in\{\word{e},\word{w}\}$: north, then east or west.
\item $p\in\{\word{e},\word{w}\}$ and $q=\word{s}$: east or west, then south.
\end{enumerate}
\end{lemma}
\begin{proof}
In each case $p\perp q$. Note that $v'=v_{i-1}+q=v_{i+1}-p$ is the fourth corner of the square with
corners $v_{i-1},v_i,v_{i+1}$. Suppose $v'$ is not a vertex. Then the corner flip at $v_i$ is allowed
(\cref{lem:flip}). It gives a word $w'\in T$ with the same length and the same letters, so
$w'\in W$, and the vertices of $w'$ are those of $w$ with $v_i$ replaced by $v'$. We compare
potentials.

\emph{Cases (1) and (2).} In case (1), $z(v')=z(v_{i-1})=z(v_i)-1$, since $v_i=v_{i-1}+\word{u}$ and
$v'=v_{i-1}+q$ with $q$ horizontal. In case (2), $z(v')=z(v_{i+1})=z(v_i)-1$, since
$v_{i+1}=v_i+\word{d}$ and $v'=v_{i+1}-p$ with $p$ horizontal. In both cases $v'$ has the height of a
vertex of $w$ ($v_{i-1}$ or $v_{i+1}$), so $z(v')\ge z_{\min}(w)$. And $v_i$ is not a lowest
vertex, because its neighbour $v_{i-1}$ or $v_{i+1}$ is strictly lower. Removing $v_i$ and adding $v'$ therefore
does not change the lowest level: $z_{\min}(w')=z_{\min}(w)$. Hence
\[ \psiZ(w')=\psiZ(w)-\bigl(z(v_i)-z_{\min}\bigr)+\bigl(z(v')-z_{\min}\bigr)=\psiZ(w)-1, \]
which contradicts the choice of $w$ (Step~3: $w$ has the least $\psiZ$ in $W$).

\emph{Cases (3) and (4).} Both letters are horizontal, so $z(v')=z(v_i)$ and $\psiZ(w')=\psiZ(w)$. In
case (3), $y(v')=y(v_{i-1})=y(v_i)-1$; in case (4), $y(v')=y(v_{i+1})=y(v_i)-1$, because $v'=v_{i+1}-p$
with $p$ on the $x$-axis and $v_{i+1}=v_i+\word{s}$. So $y(v')$ is the $y$-coordinate of a vertex of $w$ ($v_{i-1}$ or $v_{i+1}$), hence $y(v')\ge y_{\min}(w)$; and $v_i$ is not a vertex with least $y$, because that neighbour has smaller $y$. Removing $v_i$ and adding $v'$ therefore keeps $y_{\min}(w')=y_{\min}(w)$, and
\[ \psiY(w')=\psiY(w)-\bigl(y(v_i)-y_{\min}\bigr)+\bigl(y(v')-y_{\min}\bigr)=\psiY(w)-1. \]
 Since
$w'$ has the least $\psiZ$ too, this contradicts the choice of $w$ (Step~3: among the words with least
$\psiZ$, $w$ has the least $\psiY$).
\end{proof}

\subsection{The DMON tests and the normal-form theorem}\label{sec:dmon}

We can now state the seven conditions. The name, \emph{Dynamic Midwalk Obligation Neutralizer}, refers
to the way the search uses them (\cref{sec:search}): \dmon6 and \dmon7 create \emph{obligations} in the
middle of a walk, which the rest of the walk must discharge.

\begin{definition}[The DMON tests]\label{def:dmon}
A word $w=w_0\cdots w_{n-1}$ with vertices $v_0=0,v_1,\dots,v_n$ \emph{passes the DMON tests} if:
\begin{description}[leftmargin=1.2em,font=\normalfont\bfseries]
\item[\dmon1 (closed walk).] $n\ge4$, every $w_i$ is one of the six letters, and $v_n=0$: the walk returns to its start.
\item[\dmon2 (self-avoiding).] The vertices $v_0,\dots,v_{n-1}$ are pairwise distinct.
\item[\dmon3 (lowest start).] Every vertex $v_i$, $1\le i<n$, is greater than $v_0=0$ in the order
``first $z$, then $y$, then $x$''.
\item[\dmon4 (direction of travel).] $w_0<-w_{n-1}$ in the order
$\word{e}<\word{w}<\word{n}<\word{s}<\word{u}<\word{d}$.
\item[\dmon5 (sorted axes).] $\#_z(w)\le\#_y(w)\le\#_x(w)$.
\item[\dmon6 (curtains).] Every curtain has an interior point that is a vertex.
\item[\dmon7 (corners).] At every vertex $v_i$, $1\le i<n$, whose two letters form one of the four
patterns of \cref{lem:corner}, the point $v_{i-1}+w_i$ is a vertex.
\end{description}
\end{definition}

\dmon1 and \dmon2 together say that $w$ is a polygon word. \dmon3, \dmon4 and \dmon5 fix the position
of the polygon, so that the search meets each polygon in only one of its many positions. \dmon3 picks
the starting vertex: the lowest one. A polygon through its lowest vertex can still be read in two
directions, and \dmon4 picks one of them (\cref{fig:origin}). Indeed, by \dmon3 both neighbours $v_1$
and $v_{n-1}$ of the origin are greater than it, so $w_0$ and $-w_{n-1}$ (the steps from the origin to
$v_1$ and to $v_{n-1}$) both lie in $\{\word{e},\word{n},\word{u}\}$, and they differ because $v_1\ne
v_{n-1}$. Reading the polygon backwards exchanges them. So exactly one of the two readings has
$w_0<-w_{n-1}$. Without \dmon4 the search would find every polygon twice and take about twice as long.

\begin{figure}[t]
\centering
\FigOrigin
\caption{\dmon4. At its lowest vertex the polygon has two edges, here towards $\word{e}$ and
$\word{u}$. (a) Read in one direction, the word starts with $w_0=\word{e}$ and ends by arriving from
$\word{u}$, so $-w_{n-1}=\word{u}$. Since $\word{e}<\word{u}$, \dmon4 holds. (b) Read in the other
direction, $w_0=\word{u}>\word{e}=-w_{n-1}$, and \dmon4 fails. So each polygon is found in exactly one
direction.}
\label{fig:origin}
\end{figure}

\dmon6 and \dmon7 are different in kind. Each has the form ``some point of a small finite set is a
vertex'', and the set is known as soon as a few consecutive letters are known. The vertex that
satisfies the condition, however, may be visited much later in the walk. This is what the search
exploits in \cref{sec:obligations}.

\begin{theorem}[Normal form; Lean: \lsrc{lean/Len52/NormalForm.lean}{24}{\texttt{exists\_survivor}}]\label{thm:normal}
Let $T$ be a knot class. If $T$ contains a word $u$, then $T$
contains a word $w$, not longer than $u$, that has length $4$ or passes \dmon1--\dmon7.
\end{theorem}
\begin{proof}
Let $m$ be the least length of a word in $T$, so $m$ is at most the length of $u$. If $m=4$, any word of length $4$ in $T$
will do. Otherwise $m\ge6$ by \cref{lem:parity}. Let $w$ be the word chosen in \cref{sec:choice}. It is
in $T$, so it is a polygon word: \dmon1 and \dmon2 hold. \dmon5 holds because $w\in W$. In Step~4,
$v_0$ is the least vertex in the order $(z,y,x)$ and the vertices are distinct, so every other vertex is
greater: \dmon3. The reversal in Step~4 makes $w_0<-w_{n-1}$ (they are distinct, as shown above), and
reversal keeps $v_0$: \dmon4. \dmon6 is \cref{lem:curtain} (all words of $W$ have length $m\ge6$), and
\dmon7 is \cref{lem:corner}.
\end{proof}

The words of length $4$ are the unit squares. A unit square bounds a flat disc, so it is an unknot and
is not in $T_{5_2}$ or $T_{\ne0}$; in Lean, \lsrc{lean/Len52/Coloring.lean}{497}{\texttt{square\_ok}} checks that every unit square passes the
colouring test of \cref{sec:certificates}.

\section{Stage two: the search}\label{sec:search}

The search lists, for each even $n\le34$, every word of length $n$ that passes the DMON tests (and
possibly some that do not; extra words do no harm, they are ruled out in \cref{sec:colour}). It builds
walks from the origin one step at a time, trying the six letters in the fixed order
$\word{e},\word{w},\word{n},\word{s},\word{u},\word{d}$, and it abandons a partial walk as soon as a test
shows that no completion to a closed walk of length $n$ can pass \dmon1--\dmon7. This section describes
the tests, explains why each is sound, and then proves that the search misses nothing.

\subsection{The state of the search}

When the search has built the prefix $w_0\cdots w_{i-1}$ and is about to try a letter $d$ as $w_i$, it
knows:
\begin{itemize}
\item the occupied points $O=\{v_0,\dots,v_i\}$ and the \emph{head} $v_i$;
\item the number $R=n-i$ of steps still to be taken, including the one being tried;
\item the number of letters used so far on each axis, and, for each axis, the first and the most recent
letter on that axis together with their positions;
\item a list $\Pi$ of pending \emph{obligations}, described next.
\end{itemize}

\subsection{Obligations}\label{sec:obligations}

\begin{figure}[t]
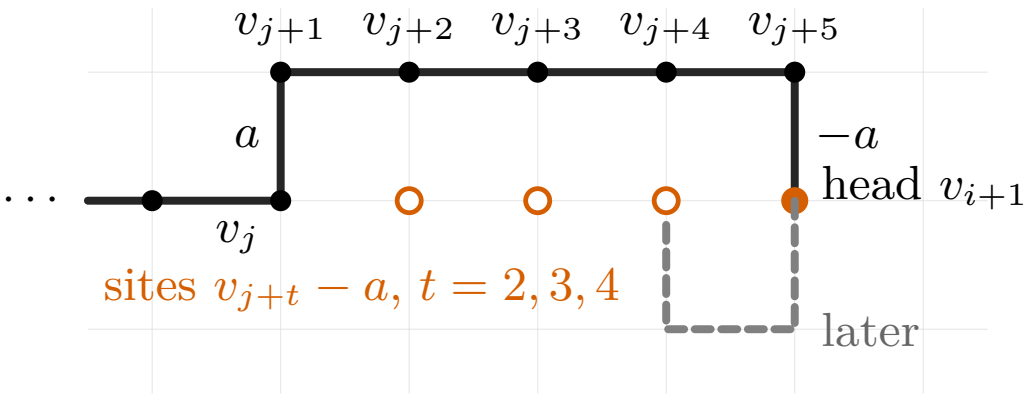

\centering
\FigObligation
\caption{An obligation, seen from the side. The step $-a$ to the head closes a curtain that started at
$v_j$ with the step $a$. Its interior points (open circles) are not yet vertices, so \dmon6 is neither
satisfied nor violated. The search records them as one obligation: the rest of the walk (dashed) must
visit at least one of them before it returns to the origin.}
\label{fig:obligation}
\end{figure}

Consider \dmon6 while the walk is being built. The moment the walk closes a curtain, by taking a step
$-a$ that answers an earlier step $a$, the interior points of the curtain are known. \dmon6 says that
one of them must be a vertex. But the walk need not have visited it yet: the condition can still be
met by a later step. So the search can neither accept nor reject the walk at this moment. Instead it
records the interior points that are still free as an \emph{obligation}: a list of lattice points, the
\emph{sites}, at least one of which the rest of the walk must visit (\cref{fig:obligation}). \dmon7 is
handled in the same way, with an obligation that has a single site $v'$.

Obligations are what make the search fast. A pending obligation constrains the rest of the walk: it
must still be possible to visit a site and come home in the remaining steps, and the site must have
room to be passed through. These are the \emph{reach} and \emph{span} tests below. When the walk
visits a site, every obligation containing that site is discharged and removed. When the walk closes,
no obligation may remain.

\subsection{The tests}\label{sec:tests}

Each test is listed with the DMON tests it comes from. We write $v_{i+1}=v_i+d$ for the new head.
\emph{Allowed} points are the points greater than the origin in the order $(z,y,x)$ that lie in the box
$|x|,|y|\le24$, $z\le24$; by \dmon3, every vertex other than $v_0$ of a word of length at most $34$
through the origin is allowed, since $|v_j|_1\le\min(j,n-j)\le17$.

\begin{figure}[t]
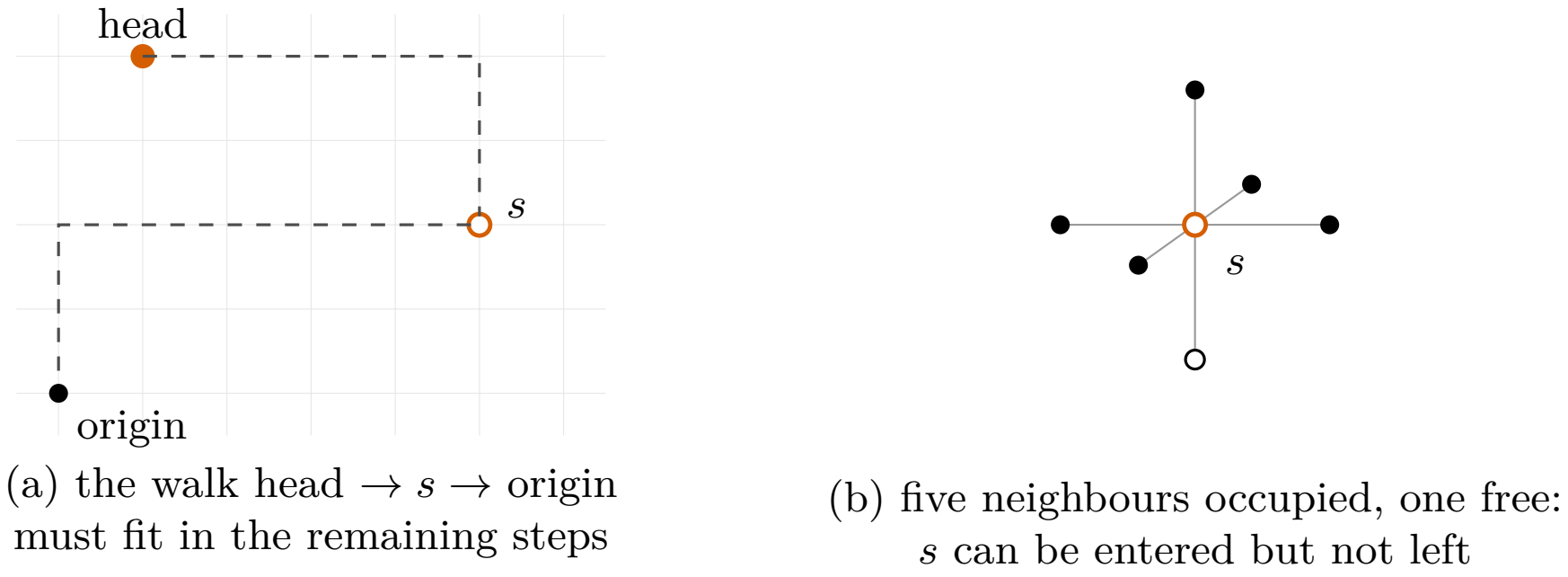

\centering
\FigReach
\caption{The reach test, shown on a grid. (a) The walk must still visit some site $s$ of each
obligation and then return to the origin. Any lattice walk from the head to $s$ and on to the origin
takes at least $|v_{i+1}-s|_1+|s|_1$ steps, so this number may not exceed the steps left. (b) The rest
of the walk enters $s$ by one neighbour and leaves by another, and both must be free (or the head, or
the origin). A site with fewer than two such neighbours can never be passed through.}
\label{fig:reach}
\end{figure}

\begin{figure}[t]
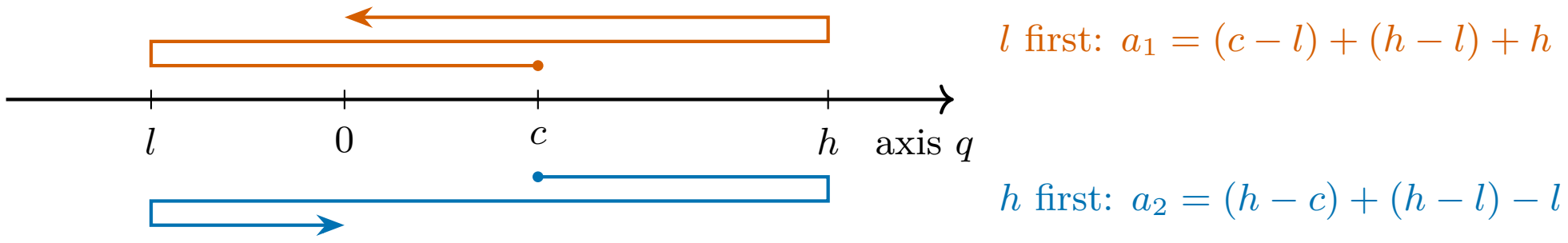

\centering
\FigSpan
\caption{The span test, on one axis. The rest of the walk starts at the head's coordinate $c$, must
reach the smallest coordinate $l$ and the largest coordinate $h$ among the single sites (and $0$), and
ends at $0$. If it reaches $l$ before $h$ (orange), it uses at least $a_1$ steps on this axis; if it
reaches $h$ first (blue), at least $a_2$. The three axes together cannot use more than the $R-1$ steps
that are left.}
\label{fig:span}
\end{figure}

\begin{description}[leftmargin=1.2em,font=\normalfont\bfseries]
\item[First step (\dmon3, \dmon4).] The first letter $w_0$ must lead to an allowed point and must not
be $\word{u}$. These are the only tests at the first step; the tests below apply from the second step on.
\item[No reversal, no U-turn (\dmon2, \dmon6).] $d\ne -w_{i-1}$, and, for $i\ge2$, $d\ne-w_{i-2}$.
\item[Self-avoidance and position (\dmon1, \dmon2, \dmon3).] If $R\ge2$: the new head $v_{i+1}$ is not
occupied, is allowed, and is within distance $R-1$ of the origin in the $\ell^1$ norm
$|v|_1=|x|+|y|+|z|$.
\item[Axis counts (\dmon5).] If $R\ge2$, with $c'_x,c'_y,c'_z$ the counts after the step:
$2\max(c'_y,c'_z)+c'_z\le n$, \ $c'_z\le c'_y+(R-1)$ and $c'_y\le c'_x+(R-1)$.
\item[Obligations (\dmon3, \dmon6, \dmon7).] After the step, first remove every obligation that has
$v_{i+1}$ among its sites. Then:
\begin{itemize}
\item \emph{curtain:} if the most recent earlier letter on the axis of $d$ is $a=-d$, at position $j$,
the letters $j+1,\dots,i-1$ are perpendicular to $a$, so $w_j\cdots w_i$ is a curtain with
$k=i-j-1$ (and $k\ge1$ by the no-reversal test). Form its interior points $v_{j+t}-a$, $2\le t\le k$.
If one of them is occupied, the curtain is satisfied. Otherwise, the allowed ones form a new
obligation; if none is allowed, discard the walk.
\item \emph{corner:} if $(w_{i-1},d)$ is one of the four patterns of \dmon7, form $v'=v_{i-1}+d$. If it
is occupied, nothing happens; if it is not allowed, discard the walk; otherwise add the obligation
$\{v'\}$.
\end{itemize}
\item[Reach (\dmon1, \dmon2, \dmon3, via the obligations).] Every pending obligation has a site $s$ such
that (a) $|v_{i+1}-s|_1+|s|_1\le R-1$, and (b) at least two of the six neighbours of $s$ are the head
$v_{i+1}$, the origin, or free and allowed (\cref{fig:reach}).
\item[Span (\dmon1, via the obligations).] If at least two obligations are pending, let $S$ be the sites
of the obligations with a single site. For each axis $q$, let $c$ be the $q$-coordinate of the head and
$[l,h]$ the smallest interval containing $c$, $0$ and the $q$-coordinates of $S$. Then
$\sum_q\min(a_1,a_2)\le R-1$, where $a_1=(c-l)+(h-l)+h$ and $a_2=(h-c)+(h-l)-l$ (\cref{fig:span}). Here
$a_1$ is the length, on the axis $q$, of the shortest path $c\to l\to h\to0$, and $a_2$ that of
$c\to h\to l\to0$ (recall $l\le0\le h$ and $l\le c\le h$); the rest of the walk visits $l$ and $h$ in one of
the two orders, so it makes at least $\min(a_1,a_2)$ steps on this axis.
\item[Closing.] At the last step ($R=1$) the search checks six conditions.
(C1, \dmon1) $v_{i+1}=0$: the walk closes.
(C2, \dmon4) $-d>w_0$.
(C3, \dmon6, \dmon7) No obligation is pending: the obligation update runs with $R-1=0$, so the reach
test fails for every obligation still pending (its site would have to be the origin, which is never a
site).
(C4, \dmon6) $w_0\ne-w_{n-2}$ and $w_1\ne-w_{n-1}$: no U-turn across the origin (a reversal
$w_0=-w_{n-1}$ is already excluded by C2).
(C5, \dmon6) For each axis whose most recent and first letters are opposite, the curtain that wraps
around the origin has an interior point that is a vertex.
(C6, \dmon5) $\#_z\le\#_y\le\#_x$.
\end{description}

\subsection{The PanDMONium theorem}

\begin{theorem}[PanDMONium; Lean: \lsrc{lean/Len52/SearchProof.lean}{20}{\texttt{search\_complete}}]\label{thm:pandmonium}
The search with the DMON tests is complete: every word of length $n\le34$ that passes \dmon1--\dmon7 is
returned by the search for length $n$.
\end{theorem}
The search is run for every even $n\le34$, and this covers every such word: it is a polygon word
(\dmon1, \dmon2), so its length is even by \cref{lem:parity}.

\begin{remark}[Parts, a computational aside]\label{rem:parts}
To balance the work over many computers, the runs for $n\ge28$ were split into $M$ parts. Part $r<M$
runs the same search, except that at depth $9$ it continues only if the $9$-letter prefix, read as a
base-$6$ number with $w_0$ as the most significant digit, is $\equiv r\pmod M$. Every prefix lies in
exactly one part, so the parts together return exactly the words of the unsplit search. The Lean
theorem is stated for the part that contains $w$ (\lsrc{lean/Len52/SearchProof.lean}{20}{\texttt{search\_complete}}) and for all parts together
(\lsrc{lean/Len52/SearchProof.lean}{27}{\texttt{search\_complete\_parts}}); this changes nothing in the mathematics.
\end{remark}

The proof shows that no test ever discards a prefix of $w$. Since the search tries all six letters at
every node, it then follows the walk of $w$ letter by letter until $w$ is closed and returned. Fix $w$,
with vertices $v_0,\dots,v_n$ ($v_n=v_0=0$), and let $n\ge6$ (for $n=4$ no word passes \dmon1--\dmon7: a word
of length $4$ that passes \dmon1 and \dmon2 is a unit square $a,b,-a,-b$, and its stretch $a,b,-a$ is a
curtain with $k=1$, which has no interior points). Throughout, ``the step $i$'' means
extending the prefix $w_0\cdots w_{i-1}$ by $d=w_i$, so the new head is $v_{i+1}$, and $R=n-i$.

\begin{lemma}[The search state along $w$]\label{lem:state}
When the search reaches the prefix $w_0\cdots w_{i-1}$, its occupied set is exactly $\{v_0,\dots,v_i\}$,
its head is $v_i$, and its counts and first/most recent letters are those of this prefix.
\end{lemma}
\begin{proof}
By induction on $i$: each step adds the new head to the occupied set and updates the counts and letters,
and after the search returns from a child it removes the head it added. (Lean: \lsrc{lean/Len52/Search.lean}{191}{\texttt{dfs}} returns its
occupancy array unchanged, SP/Code.lean.)
\end{proof}

\begin{lemma}[Obligation invariant]\label{lem:invariant}
Along $w$, after each step $i$, every pending obligation has a site that is a vertex $v_m$ of $w$ with
$i+2\le m\le n-1$. Moreover the obligation update at step $i$ never discards the walk.
\end{lemma}
\begin{proof}
By induction on $i$. Before step $i$ every obligation has such a site $v_m$ with $m\ge i+1$ (for $i=0$
there are none). The removal at step $i$ deletes every obligation containing $v_{i+1}$; any other
obligation keeps its site $v_m$, and now $m\ge i+2$.

\emph{New curtain obligations.} Suppose step $i$ closes a curtain: the most recent earlier letter on the
axis of $d$ is $w_j=a=-d$. The letters $w_{j+1},\dots,w_{i-1}$ are not on this axis (because $w_j$ is
the most recent one), so $w_j\cdots w_i$ is a curtain of $w$ with $k=i-j-1\ge1$ and $k+2=i-j+1\le n$.
By \dmon6 some interior point $v_{j+t}-a$, $2\le t\le k$, is a vertex $v_m$ of $w$, and $m\le n-1$. If
any interior point is already occupied (for example this one, when $m\le i+1$), the curtain counts as
satisfied, the search adds nothing, and it does not discard the walk. Otherwise every interior point is
free; in particular $m\ge i+2$, the point $v_m$ is free, and it is allowed (as a vertex of $w$ other than $v_0$). So it is among
the sites of the new obligation; in particular the list of allowed sites is not empty and the walk is
not discarded.

\emph{New corner obligations.} If $(w_{i-1},w_i)$ is one of the patterns of \dmon7 (at the vertex
$v_i$, $1\le i<n$), then by \dmon7 the point $v'=v_{i-1}+w_i$ is a vertex $v_m$. If $m\le i+1$ it is
occupied and nothing is added; otherwise $m\ge i+2$, $v'$ is allowed, and the new obligation $\{v'\}$
has the required site.
\end{proof}

\begin{proof}[Proof of \cref{thm:pandmonium}]
We show that every test passes at every step of $w$.

\emph{First step.} $v_1$ is allowed by \dmon3. If $w_0=\word{u}$, then \dmon4 forces $-w_{n-1}>\word{u}$,
so $-w_{n-1}=\word{d}$, $w_{n-1}=\word{u}$, and $v_{n-1}=v_n-\word{u}$ has $z=-1$, which contradicts
\dmon3.

\emph{No reversal.} If $w_i=-w_{i-1}$, then $v_{i+1}=v_{i-1}$, which contradicts \dmon2 (if $i+1=n$,
it says $v_{i-1}=v_0$ with $i-1\ge1$).

\emph{No U-turn.} Suppose $w_i=-w_{i-2}$ with $i\ge2$. If $w_{i-1}$ is on the same axis as $w_i$, then
$w_{i-1}=-w_i$ or $w_{i-1}=w_i=-w_{i-2}$, and the no-reversal argument applies at step $i$ or $i-1$.
Otherwise $w_{i-2},w_{i-1},w_i$ is a curtain with $k=1$; it has no interior points ($2\le j\le1$ is
impossible), so it violates \dmon6.

\emph{Self-avoidance and position} ($R\ge2$, so $i+1\le n-1$). $v_{i+1}$ is not in
$\{v_0,\dots,v_i\}$ by \dmon2, and it is allowed by \dmon3 and the box bound. The remaining $R-1$
steps of $w$ lead from $v_{i+1}$ to $v_n=0$, and each changes the $\ell^1$ norm by at most one, so
$|v_{i+1}|_1\le R-1$.

\emph{Axis counts.} Let $X,Y,Z$ be the final counts of $w$. Then $Z\le Y\le X$ (\dmon5) and
$X+Y+Z=n$, so $2Y+Z\le n$. Each final count is at least the current one and at most the current one
plus the $R-1$ remaining steps. Hence $2\max(c'_y,c'_z)+c'_z\le 2Y+Z\le n$, $c'_z\le Z\le Y\le
c'_y+(R-1)$, and $c'_y\le Y\le X\le c'_x+(R-1)$.

\emph{Obligations.} \Cref{lem:invariant}.

\emph{Reach.} Take an obligation and its site $s=v_m$, $i+2\le m\le n-1$, from \cref{lem:invariant}.
The walk of $w$ goes from $v_{i+1}$ to $v_m$ in $m-i-1$ steps and from $v_m$ to $v_n=0$ in $n-m$ steps,
so $|v_{i+1}-s|_1+|s|_1\le n-i-1=R-1$. The neighbours $v_{m-1}$ and $v_{m+1}$ of $s$ (with
$v_n=v_0$) are two different neighbours. Each of them is the head (if $m-1=i+1$), the origin (if
$m+1=n$), or a vertex $v_l$ with $i+2\le l\le n-1$, which is not yet occupied and is allowed.

\emph{Span.} The sites of single-site obligations are later vertices of $w$ (\cref{lem:invariant}).
The rest of $w$ is a walk of $R-1$ unit steps from $v_{i+1}$ to $0$ that visits all of them. On the
axis $q$ its coordinate starts at $c$, ends at $0$, and takes the values $l$ and $h$. If it takes the
value $l$ before $h$, the number of steps on this axis is at least $(c-l)+(h-l)+(h-0)=a_1$; otherwise
at least $(h-c)+(h-l)+(0-l)=a_2$. Adding over the axes gives at most $R-1$ steps in all.

\emph{Closing} (step $i=n-1$). $v_n=0$ by \dmon1, and $-w_{n-1}>w_0$ by \dmon4. By
\cref{lem:invariant} every pending obligation would have a site $v_m$ with $n+1\le m\le n-1$, which is
impossible, so none is pending. Suppose $w_0=-w_{n-2}$. If $w_{n-1}$ is on the same axis, then
$w_{n-1}=-w_{n-2}$ or $w_{n-1}=-w_0$, a reversal, which the no-reversal argument excludes (cyclically,
with $v_n=v_0$). Otherwise $w_{n-2},w_{n-1},w_0$ is a curtain with $k=1$ (\dmon6 is cyclic), which has no
interior points, so it violates \dmon6. In the same way, if $w_1=-w_{n-1}$, then either $w_0$ is on the
same axis and $w_0=-w_1$ or $w_0=-w_{n-1}$ is a reversal, or $w_{n-1},w_0,w_1$ is a curtain with $k=1$,
which violates \dmon6. For an axis whose most recent letter $w_{j_l}$ and first letter $w_{j_f}$ are
opposite, the letters after $w_{j_l}$ and before $w_{j_f}$ are on other axes, so they form a curtain
that wraps around the origin, with $k=(n-j_l-1)+j_f\ge1$ ($k=0$ would give $v_{n-1}=v_1$) and
$k\le n-2$ (because $j_f<j_l$); \dmon6
gives an interior point that is a vertex, and at the end every vertex is occupied. Finally
$\#_z\le\#_y\le\#_x$ is \dmon5.

\emph{Parts} (\cref{rem:parts}). In the part $r$ equal to the base-$6$ value of $w_0\cdots w_8$ modulo $M$,
the prefix of $w$ is kept at depth $9$.

So no test discards a prefix of $w$, and by \cref{lem:state} the search follows $w$ to the end and
returns it.
\end{proof}

\subsection{The size of the search, and a new proof that \texorpdfstring{$\Len(3_1)=24$}{Len(3\_1) = 24}}

\begin{figure}[t]
\centering
\includegraphics[width=\linewidth]{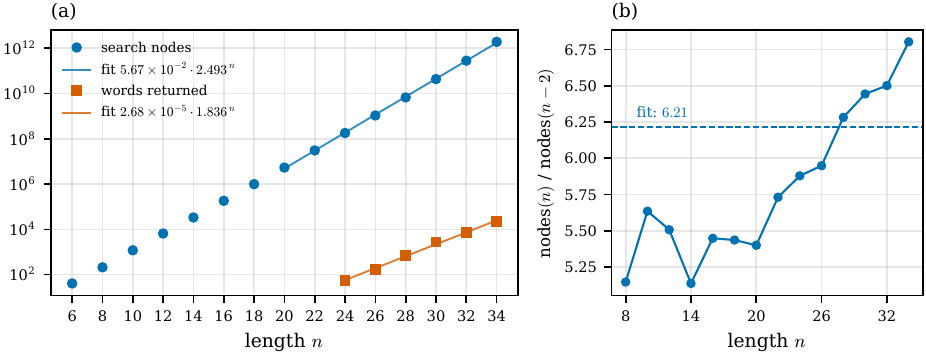}
\caption{(a) Search nodes (blue) and returned words (orange) per length, on a logarithmic scale, with
least-squares fits of $\log y$ against $n$: nodes $\approx \NodeConst\cdot \NodeBase^{\,n}$ (fitted for
$20\le n\le34$) and words $\approx \WordConst\cdot\WordBase^{\,n}$ ($24\le n\le34$, the lengths with
knotted words). Shorter lengths are left out of the node fit because the growth factor is still
rising there, see (b); continued to $n<20$, the fitted line lies below the counts. Exponential growth is
expected: the number $p_n$ of lattice polygons of length $n$ (zero for odd $n$) satisfies $p_n^{1/n}\to\mu$ along even $n$ (Hammersley
\cite{Ham61}; see \cite[\S3.2]{MS93}), with $\mu\approx4.684$ (Clisby \cite{Cli13}), so $p_n$ grows by about
$\mu^2\approx21.9$ per two steps. The DMON tests cut this down to about $6$ per two steps. (b) The
points in (a) are close to, but not exactly on, a straight line: the growth factor per two steps
rises slowly, from \RatioFirst{} at $n=8$ to \RatioLast{} at $n=34$ (the dashed line is the fitted
factor $\NodeBase^2=\NodeRatio$). We know of no formula for this factor.}
\label{fig:growth}
\end{figure}

\Cref{tab:runs} lists the runs. For lengths $n\le26$ the search ran in one part; for $n=28,30,32,34$
it was split into $2$, $64$, $256$ and $1024$ parts. That is \num{1358} parts in all. \Cref{fig:growth}
shows how the search grows.

\begin{table}[t]
\centering
\caption{The proof runs. For each length $n$: the number of parts, the search nodes summed over the
parts, and the number of distinct words returned. Every returned word passed the colouring test of
\cref{sec:certificates}. For split runs the node sums count the shallow part of the tree once per part.
No word of length at most $22$ passes the DMON tests. The same numbers are in the record of the check of the
computation, \lfile{out/lean/COMPCERT.txt}{\texttt{out/lean/COMPCERT.txt}}.}
\label{tab:runs}
\begin{tabular}{rrrr}
\toprule
$n$ & parts & nodes & words \\
\midrule
4 & 1 & \num{9} & \num{0} \\
6 & 1 & \num{41} & \num{0} \\
8 & 1 & \num{211} & \num{0} \\
10 & 1 & \num{1189} & \num{0} \\
12 & 1 & \num{6548} & \num{0} \\
14 & 1 & \num{33635} & \num{0} \\
16 & 1 & \num{183243} & \num{0} \\
18 & 1 & \num{996110} & \num{0} \\
20 & 1 & \num{5378764} & \num{0} \\
22 & 1 & \num{30829429} & \num{0} \\
24 & 1 & \num{181235380} & \num{56} \\
26 & 1 & \num{1078116768} & \num{168} \\
28 & 2 & \num{6772583100} & \num{712} \\
30 & 64 & \num{43638057581} & \num{2782} \\
32 & 256 & \num{283692993804} & \num{7212} \\
34 & 1024 & \num{1929898505964} & \num{22070} \\
\bottomrule
\end{tabular}

\end{table}

The empty rows $n\le22$ give a new computer proof of Diao's theorem~\cite{Diao93}. Its mathematical
steps are the Lean theorems above; the fact that the searches for $n\le22$ return no word is printed by
the same compiled program (the line \texttt{RESULT \dots\ words=0} in the output of each part, for example \lfile{out/lean/parts/n22_check.part0_1.txt}{that of $n=22$}). This fact is
not part of \lsrc{lean/Len52/Cert.lean}{29}{\texttt{CompCert}}, which only says that every returned word passes the colouring test. It is
recorded in the computation records of \cref{sec:lean}, for these ten runs.

\begin{corollary}[Diao]\label{cor:trefoil}
Every non-trivial lattice knot has at least $24$ edges, and $\Len(3_1)=24$.
\end{corollary}
\begin{proof}
Let $T_{\ne0}$ be the set of polygon words whose polygon is knotted. It is a knot class, by the remark after
\cref{cor:knotclass}. Suppose $T_{\ne0}$ contained a word of length at most
$22$. By \cref{thm:normal} it would contain a word $w$ of length at most $22$ that is a unit square or
passes \dmon1--\dmon7. A unit square is unknotted. By \cref{thm:pandmonium}, $w$ would be returned by
the search for its length, but the searches for $n\le22$ return nothing (\cref{tab:runs}). So every
knotted lattice polygon has at least $24$ edges. Since $24$-edge trefoils exist, that is the minimal length.
\begin{notconvinced}
The 24-step polygon
$\word{eeeuuswwdnneeesswwnuwwdd}$, one of the words returned at $n=24$, has a three-crossing diagram
whose PD code (\cref{sec:diagrams}) along $(7,13,31)$ is (Lean: \lsrc{lean/Len52/Figure.lean}{58}{\texttt{wTre\_pd}}; it is the polygon of
\cref{fig:certex})
\[ [6,3,1,4],\ [4,1,5,2],\ [2,5,3,6]. \]
In all three crossings the over-strand enters along the second entry ($3\to4$, $1\to2$, $5\to6$), so
each $X[i,j,k,l]$ becomes $X[j,k,l,i]$. Switching every crossing turns these into $[3,1,4,6]$,
$[1,5,2,4]$, $[5,3,6,2]$, which are, crossing by
crossing, the three crossings $X_2$, $X_1$, $X_3$ of the KnotInfo code $X_1[1,5,2,4]$, $X_2[3,1,4,6]$,
$X_3[5,3,6,2]$ of the trefoil~\cite{KnotInfo}; no renumbering of the edges is needed. So the diagram of
this polygon is the KnotInfo diagram of the trefoil with every crossing switched, a diagram of the
mirror image, and by the argument of \cref{sec:upper} (the same PD code gives the same knot) this polygon is a trefoil (the mirror image of the
tabulated one, which has the same length).
\end{notconvinced}
\end{proof}

\section{Stage three: ruling out \texorpdfstring{$5_2$}{5\_2} with Fox colourings}\label{sec:colour}

Each returned word is a lattice polygon of some knot type. One could find each type by simplifying a
diagram with Reidemeister moves. But we do not need to know \emph{which} knot each word is; we only
need the binary answer ``$5_2$ or not''. Fox $7$-colourings give this answer, with a certificate that
is checked by one product of small integer matrices (\cref{lem:certsound}).

\subsection{The number of colourings is a knot invariant}

\begin{theorem}[Fox; with \cref{lem:fiftytwo} it gives the Lean hypothesis \lsrc{lean/Len52/Statement.lean}{29}{\texttt{TopHyp}}]\label{thm:fox}
For a knot $K$, all regular diagrams of $K$ and of its mirror image $K^*$ have the same number of Fox
$7$-colourings.
\end{theorem}

The plan of the proof: we describe the colourings of a diagram as the homomorphisms from the knot group
to a fixed finite group, with one extra condition. That set depends only on the group, and the group
depends only on the knot. We first set up the three ingredients.

\emph{The dihedral group $D_7$.} Place the numbers $0,1,\dots,6$ at the corners of a regular heptagon in
cyclic order, so that $\Z/7$ is the set of corners. The symmetries of the heptagon form the dihedral
group $D_7$ of order $14$. It is generated by the rotation $\rho(t)=t+1$ and the reflection
$\tau(t)=-t$, with the relations
\[ \rho^7=1,\qquad \tau^2=1,\qquad \tau\rho\tau=\rho^{-1}. \]
Its elements are the $7$ rotations $t\mapsto t+c$ and the $7$ reflections $t\mapsto -t+c$
($c\in\Z/7$). For $a\in\Z/7$ let
\[ r_a(t)=2a-t, \]
the reflection that fixes the corner $a$. Since $2$ is invertible mod $7$ ($2\cdot4\equiv1$), every
reflection $t\mapsto -t+c$ equals $r_a$ for exactly one $a$, namely $a=4c$. So the seven reflections are
$r_0,\dots,r_6$, and $r_a=r_b$ only if $a=b$. Two computations will be used:
\[ r_a^{-1}=r_a, \qquad r_br_ar_b=r_{2b-a}, \]
the second because $r_b(r_a(r_b(t)))=2b-(2a-(2b-t))=2(2b-a)-t$.

\emph{The map $\sigma$.} Every element of $D_7$ has the form $t\mapsto\varepsilon t+c$ with
$\varepsilon=\pm1$. Let $\sigma:D_7\to\Z/2$ be $0$ if $\varepsilon=1$ (a rotation) and $1$ if
$\varepsilon=-1$ (a reflection). It is a homomorphism, because composing two such maps multiplies their
$\varepsilon$'s.

\emph{The knot group and the map $\alpha$.} The \emph{knot group} of $K$ is the fundamental group
$G=\pi_1(\R^3\setminus K)$. Fix an orientation of $K$ and a regular diagram with arcs $x_1,\dots,x_c$
($c\ge1$). The Wirtinger presentation (E2; \cite[Ch.~3, Knot groups]{BZ}; \cite[Ch.~3, \S D]{Rol76}; \cite[Ch.~11]{Lic97})
says that $G$ is generated by elements $x_1,\dots,x_c$, one loop around each arc, with one relation per
crossing:
\[ x_{\mathrm{out}}=x_{\mathrm{over}}^{\varepsilon}\,x_{\mathrm{in}}\,x_{\mathrm{over}}^{-\varepsilon}, \]
where $x_{\mathrm{over}}$, $x_{\mathrm{in}}$, $x_{\mathrm{out}}$ are the over-arc and the incoming and
outgoing under-arcs, and $\varepsilon=\pm1$ depends on the sign of the crossing and on the convention,
the same for all loops, by which each loop is oriented (the right-hand rule)~\cite[Ch.~3]{BZ}. Its value plays no role below, because every element we
substitute for $x_{\mathrm{over}}$ is its own inverse. (If $c=0$, the projection is
injective on $K$, so $K$ is the graph of a continuous height function $f$ over the simple closed polygon
$C=\pi(K)$ in the plane. Extend $f$ continuously to the whole plane (Tietze's extension theorem). The
shear $(X,Y,H)\mapsto(X,Y,H-f(X,Y))$ is an orientation-preserving homeomorphism of $\R^3$ that maps $K$
onto $C$, and by the Schoenflies theorem for polygons~\cite[Ch.~4]{Moi77} $C$ bounds a disc in the plane. So $K$ is
unknotted, and $G\cong\Z$, generated by one loop around $K$.)
\begin{itemize}
\item Sending every $x_i$ to $1$ defines a homomorphism $\lambda:G\to\Z$, because both sides of every
relation have total exponent $1$. Geometrically, $\lambda(\gamma)$ is the linking number of a loop
$\gamma$ with $K$: how many times $\gamma$ winds around the knot, counted with sign.
\item Let $\alpha=\lambda\bmod 2:G\to\Z/2$. So $\alpha(\gamma)$ says whether $\gamma$ winds around $K$
an odd number of times.
\item \emph{$\alpha$ is the only surjective homomorphism $G\to\Z/2$.} Let $\beta:G\to\Z/2$ be a
homomorphism. Each relation shows that $x_{\mathrm{out}}$ is conjugate to $x_{\mathrm{in}}$; going
along the knot, every arc is followed by the next, so all generators are conjugate, and $\beta$ takes
the same value on all of them ($\Z/2$ is abelian). If $\beta$ is surjective this value is $1$, so
$\beta=\alpha$ on the generators, hence everywhere.
\end{itemize}
The last point is a statement about the group $G$ alone: it does not mention the diagram. This is what
makes the count below independent of the diagram.

\begin{proof}[Proof of \cref{thm:fox}]
Put
\[ \operatorname{Hom}^*(G,D_7)=\{\varphi:G\to D_7 \text{ a homomorphism with } \sigma\circ\varphi=\alpha\}. \]

\emph{Step 1: its size depends only on the knot type, and is the same for $K^*$.} Let $K'$ be
equivalent to $K$, or let $K'=K^*$. There is a homeomorphism $h$ of $\R^3$ with $h(K)=K'$ (for $K^*$, a
reflection). It restricts to a homeomorphism of the complements and so induces an isomorphism
$h_*:G\to G'$ of the knot groups (after a change of base point, which is again an isomorphism). The map
$\alpha'\circ h_*$ is a surjective homomorphism $G\to\Z/2$, so it equals $\alpha$ by uniqueness. Hence
$\varphi'\mapsto\varphi'\circ h_*$ is a bijection from $\operatorname{Hom}^*(G',D_7)$ to
$\operatorname{Hom}^*(G,D_7)$.

\emph{Step 2: for every regular diagram, the colourings correspond one-to-one to
$\operatorname{Hom}^*(G,D_7)$.} Let $c\ge1$ and let $a=(a_1,\dots,a_c)$ assign a colour $a_i\in\Z/7$
to each arc. Send each generator $x_i$ to the reflection $r_{a_i}$. The relation at a crossing becomes
\[ r_{a_{\mathrm{out}}}=r_{a_{\mathrm{over}}}^{\varepsilon}\,r_{a_{\mathrm{in}}}\,r_{a_{\mathrm{over}}}^{-\varepsilon}=r_{a_{\mathrm{over}}}\,r_{a_{\mathrm{in}}}\,r_{a_{\mathrm{over}}}=r_{2a_{\mathrm{over}}-a_{\mathrm{in}}}, \]
using $r^{-1}=r$. Since distinct colours give distinct reflections, this holds exactly when
$a_{\mathrm{out}}\equiv2a_{\mathrm{over}}-a_{\mathrm{in}}$, which is the Fox rule
$2a_{\mathrm{over}}\equiv a_{\mathrm{in}}+a_{\mathrm{out}}$. So if $a$ is a colouring, the assignment
respects all relations and extends to a homomorphism $\varphi_a:G\to D_7$; and $\sigma(\varphi_a(x_i))=1=
\alpha(x_i)$ for every generator, so $\sigma\circ\varphi_a=\alpha$. Conversely, if
$\varphi\in\operatorname{Hom}^*(G,D_7)$, then $\sigma(\varphi(x_i))=\alpha(x_i)=1$, so each
$\varphi(x_i)$ is a reflection $r_{a_i}$, and the relations say that $a$ is a colouring. These two
constructions are inverse to each other. If $c=0$, the diagram has one arc and no crossings, so it has
$7$ colourings; and $G\cong\Z$, generated by a loop $x$ with $\alpha(x)=1$, so
$\operatorname{Hom}^*(G,D_7)$ consists of the $7$ maps sending $x$ to a reflection.

By Step 2 every regular diagram of $K$ has $|\operatorname{Hom}^*(G,D_7)|$ colourings, and by Step 1
this number is the same for every knot equivalent to $K$ and for $K^*$.
\end{proof}

\begin{remark}
The classical proof checks that each Reidemeister move gives a bijection of colourings~\cite{Prz98},~\cite[\S3.3]{Liv93}.
It needs Reidemeister's theorem that diagrams of equivalent knots are related by these moves~\cite{Rei27},~\cite[Ch.~1]{BZ}; the proof
above needs only the Wirtinger presentation.
\end{remark}

\subsection{The colourings of \texorpdfstring{$5_2$}{5\_2}}

\begin{figure}[t]
\centering
\includegraphics[width=\linewidth]{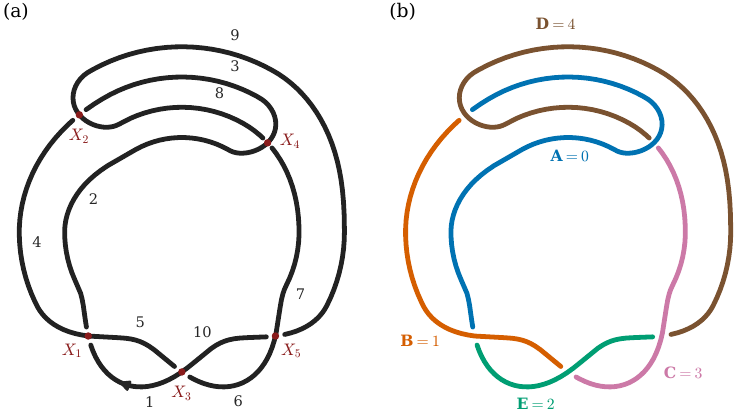}
\caption{The standard diagram of $5_2$, drawn as a twisted band whose ends are clasped. (a) The edges
$1,\dots,10$ (the arrow on edge $1$ shows the orientation) and the crossings $X_1,\dots,X_5$. For
example, at $X_1$ the under-strand runs from edge $1$ to edge $2$ and the over-strand consists of edges
$4$ and $5$: this is $X_1[1,5,2,4]$. (b) The five arcs $A=\{2,3\}$, $B=\{4,5\}$, $C=\{6,7\}$,
$D=\{8,9\}$, $E=\{10,1\}$ and the non-constant Fox $7$-colouring $(A,B,C,D,E)=(0,1,3,4,2)$. Check at
$X_1$: the over-arc is $B$, the under-arcs are $E$ and $A$, and $2\cdot1\equiv2+0$.}
\label{fig:std52}
\end{figure}

KnotInfo~\cite{KnotInfo} lists the PD code (\cref{sec:diagrams}) of $5_2$ as
\[ X_1[1,5,2,4],\ X_2[3,9,4,8],\ X_3[5,1,6,10],\ X_4[7,3,8,2],\ X_5[9,7,10,6]. \]
\Cref{fig:std52}a shows a diagram with exactly this code: the edge labels and crossing names in the
figure can be read off and compared with the list, crossing by crossing.

\begin{lemma}\label{lem:fiftytwo}
Every regular diagram of $5_2$ or $5_2^*$ has exactly $49$ Fox $7$-colourings; in particular it has a
non-constant one.
\end{lemma}
\begin{proof}
By \cref{thm:fox} it suffices to count the colourings of the standard diagram of \cref{fig:std52}.
(\Cref{thm:fox} is stated for regular projections of polygonal knots; replacing the smooth arcs of the
drawing by fine polygonal arcs, lifting them to $\R^3$ with heights that respect the crossings, and
keeping every vertex away from the crossings gives a polygonal knot with a regular linear projection
and the same crossings, arcs and Fox equations.)
\emph{Arcs.} An arc ends at each under-passage. The under-strands run $1\to2$ (at $X_1$), $3\to4$ ($X_2$),
$5\to6$ ($X_3$), $7\to8$ ($X_4$) and $9\to10$ ($X_5$), so the arcs are $A=\{2,3\}$, $B=\{4,5\}$,
$C=\{6,7\}$, $D=\{8,9\}$ and $E=\{10,1\}$. \emph{Equations.} The over-strand at $X_1$ is $\{5,4\}$, which
lies in $B$; at $X_2$ it is $\{9,8\}\subset D$; at $X_3$, $\{1,10\}\subset E$; at $X_4$,
$\{3,2\}\subset A$; at $X_5$, $\{7,6\}\subset C$. With the under-arcs read off in the same way, the five
Fox equations are
\[ 2B=E+A,\quad 2D=A+B,\quad 2E=B+C,\quad 2A=C+D,\quad 2C=D+E \pmod 7. \]
\emph{Solving.} Put $A=a$ and $B=a+b$ (any $a,b\in\Z/7$; this is just a change of variables). The first
equation gives $E=2B-A=a+2b$. The second gives $2D=A+B=2a+b$; multiplying by $4=2^{-1}$ gives
$D=a+4b$. The third gives $C=2E-B=a+3b$. The two remaining equations are now automatic: the fourth
reads $2a\equiv C+D=2a+7b\equiv2a$, and the fifth reads $2(a+3b)=2a+6b\equiv D+E=2a+6b$. So the
colourings are exactly
\[ (A,B,C,D,E)=a\,(1,1,1,1,1)+b\,(0,1,3,4,2),\qquad a,b\in\Z/7, \]
which gives $49$ colourings, $7$ of them constant ($b=0$). (A brute-force check over all $7^5$
assignments gives the same $49$.)
\end{proof}

For the theorem we need less: only that some diagram of a polygon of type $5_2$ has a non-constant
colouring, because \cref{thm:fox} then transfers it to every diagram. For the 36-step polygon this is
checked directly in Lean: its diagram along $(1,-19,40)$ (\lsrc{lean/Len52/Coloring.lean}{528}{\texttt{w52\_coloring}}) and along $(1,-1,4)$,
the one drawn in \cref{fig:polygon} (\lsrc{lean/Len52/Figure.lean}{27}{\texttt{fig\_coloring}}), both have the colouring $(0,1,3,4,2)$. The
count of $49$ is not formalised; it is not needed. In this form the argument never uses the name ``$5_2$'' (see \cref{sec:upper}).

\subsection{Certificates that a diagram has only constant colourings}\label{sec:certificates}

For each returned word $w$, the program \lsrc{lean/Len52/Coloring.lean}{330}{\texttt{colorCheck}} produces a regular diagram of $|w|$ and proves
that all its Fox $7$-colourings are constant. We describe each part, and then work through an example.

\emph{The projection.} Fix a direction $D=(D_x,D_y,D_z)\in\Z^3$ with no zero coordinate. A point
$p=(x,y,z)$ is drawn at
\[ \pi_D(p)=(D_zx-D_xz,\ D_zy-D_yz)\in\Z^2 \]
and has \emph{height} $h_D(p)=D_xx+D_yy+D_zz$. The map $\pi_D$ is linear with kernel spanned by $D$, so
it is the projection along $D$ followed by a linear change of coordinates in the plane; it is chosen
because it maps lattice points to integer points, so that all computations are exact. At a crossing,
the strand with the larger height (nearer a viewer far away in direction $+D$) is the over-strand.

\emph{Regularity.} The program checks, with exact rational arithmetic, that no edge is mapped to a
point; that two edges sharing a vertex have images meeting only in the image of that vertex; that two
edges sharing no vertex have disjoint images, or images that cross in a single point interior to both,
with different heights there; and that no two crossing points coincide. These are exactly the
conditions for a regular projection of a polygon.

\emph{Arcs.} Walking along $|w|$ from $v_0$, list the under-passages in order: $u_0,\dots,u_{c-1}$. Arc
$e$ runs from $u_e$ to $u_{e+1}$ (indices mod $c$). At the crossing with under-passage $u_e$ the
incoming under-arc is $e-1$ and the outgoing one is $e$.

\emph{The Fox matrix.} Write a colouring as a vector $x\in(\Z/7)^c$. The crossing with under-passage
$u_e$ and over-arc $o$ gives the equation $2x_o-x_{e-1}-x_e\equiv0$. Collect these as the rows of a
$c\times c$ integer matrix $F$ (entries $2$, $-1$, $-1$, added where two coincide). Then $x$ is a
colouring exactly when $Fx\equiv0\pmod7$. Every row of $F$ sums to $0$, so the constant vectors are
always solutions.

\emph{The certificate.} The program finds, by Gaussian elimination mod $7$, a $(c-1)\times c$ matrix
$L$ such that
\[ LF\equiv E\pmod 7,\qquad\text{where row $k$ of $E$ is } e_k-e_0\quad(k=1,\dots,c-1), \]
and $e_k$ is the $k$-th unit row vector. It then multiplies $L$ by $F$ and \emph{checks} the identity
entry by entry. The elimination is not trusted: if it produced a wrong $L$, the check would fail.

\begin{lemma}[Soundness of certificates; Lean: \lsrc{lean/Len52/Coloring.lean}{332}{\texttt{colorCheck\_sound}}]\label{lem:certsound}
If the check $LF\equiv E$ succeeds, every Fox $7$-colouring of the diagram is constant.
\end{lemma}
\begin{proof}
Let $x$ be a colouring, so $Fx\equiv0$. Then $Ex=(LF)x=L(Fx)\equiv0$. Row $k$ of $Ex$ is
$x_k-x_0$. So $x_k\equiv x_0$ for every $k$, and $x$ is constant.
\end{proof}

When does a certificate exist? Exactly when the colourings are only the constant ones. Indeed, the row
space of $F$ (over the field $\Z/7$) lies in the space $\{y:\sum_k y_k=0\}$ of dimension $c-1$, because
the rows sum to zero. If only constant colourings exist, the solution space of $Fx=0$ has dimension $1$,
so $F$ has rank $c-1$ and its row space is all of $\{y:\sum y_k=0\}$. Each $e_k-e_0$ lies in that space,
so it is a combination of rows of $F$, and the coefficients form row $k$ of $L$.

\emph{Directions.} The program tries the six directions
$(7,13,31)$, $(-28,-45,32)$, $(1,-19,40)$, $(11,-37,12)$, $(5,17,23)$, $(-3,29,19)$ in this order, and
accepts the word as soon as one direction gives a regular diagram with a valid certificate. A regular
diagram without crossings has a single arc and only the constant colourings; the program accepts it
directly. If no
direction worked, the program would report failure for that part, and the proof would not go through.
This never happened.

\begin{figure}[t]
\centering
\includegraphics[width=0.95\linewidth]{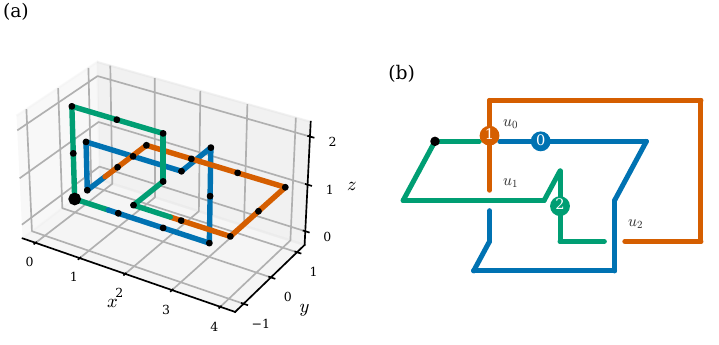}
\caption{The polygon of \cref{ex:cert} (a) and its diagram along $D=(7,13,31)$ (b). The three arcs
are numbered $0,1,2$ and coloured; the under-passages $u_0,u_1,u_2$ are numbered in the order in which
the walk from $v_0$ (black dot) meets them.}
\label{fig:certex}
\end{figure}

\begin{example}[A worked certificate]\label{ex:cert}
The word $w=\word{eeeuuswwdnneeesswwnuwwdd}$ is one of the $56$ words returned at length $24$. Its
projection along the first direction $D=(7,13,31)$ is regular with three crossings
(\cref{fig:certex}). The arcs are $0,1,2$ and the Fox matrix, with one row per crossing (ordered by
under-passage), is
\[ F=\CertF\equiv\CertFmod\pmod7. \]
For example, the first row says: at the crossing with under-passage $u_0$, the over-arc is $1$ and the
under-arcs are $2$ (incoming) and $0$ (outgoing), so $2x_1-x_2-x_0\equiv0$. Elimination gives
\[ L=\CertL, \qquad LF\equiv\CertLF=\begin{pmatrix}e_1-e_0\\ e_2-e_0\end{pmatrix}\pmod 7. \]
By \cref{lem:certsound} this diagram has only the $7$ constant $7$-colourings. (It has $9$
$3$-colourings: this polygon is a trefoil, \cref{cor:trefoil}.)
\end{example}

\subsection{The lower bound}

\begin{theorem}[Lower bound; Lean: \lsrc{lean/Len52/Main.lean}{22}{\texttt{no\_short}}]\label{thm:lower}
Every lattice polygon of type $5_2$ or $5_2^*$ has at least $36$ edges.
\end{theorem}
\begin{proof}
Suppose $T_{5_2}$ contains a word of length at most $34$. By \cref{thm:normal} it contains a word $w$ of
length at most $34$ that is a unit square or passes \dmon1--\dmon7. A unit square is unknotted, so $w$
passes the DMON tests, and by \cref{thm:pandmonium} the search returns $w$ in some part. The
computation (\cref{sec:lean}) shows that every returned word has a regular diagram with a valid
certificate, so by \cref{lem:certsound} that diagram has only constant colourings. But by
\cref{lem:fiftytwo} every diagram of a polygon of type $5_2$ or $5_2^*$ has a non-constant colouring.
This is a contradiction.
\end{proof}

The last step of this proof, that every regular diagram of a polygon of the class has a non-constant colouring, is
also proved in Lean, without \cref{thm:fox}, for the class of polygons $\Delta$-equivalent to a lattice image of
$|w_{36}|$ (\cref{sec:tophyp}).

\section{The upper bound}\label{sec:upper}

The word
\[ w_{36}=\word{eeennuwwwwssseennwuueedddnnuuswsswdd} \]
is a polygon word of length $36$ (Lean: \lsrc{lean/Len52/Coloring.lean}{520}{\texttt{w52\_polygon}}, \lsrc{lean/Len52/Coloring.lean}{518}{\texttt{w52\_length}}). Let $\Kft$ be the knot
type of $|w_{36}|$. We show that $\Kft$ is the knot called $5_2$ in the tables, or its mirror image;
since $\Len(K)=\Len(K^*)$, this gives $\Len(5_2)\le36$, and with \cref{thm:lower}, \cref{thm:main}.

\begin{figure}[t]
\centering
\includegraphics[width=\linewidth]{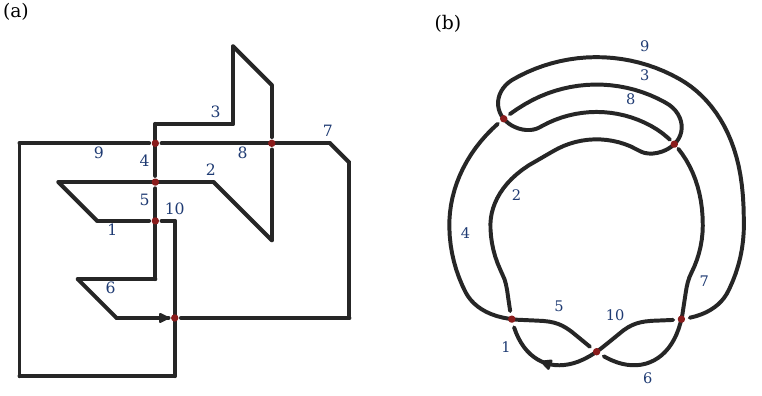}
\caption{(a) The diagram of $|w_{36}|$ along $(1,-1,4)$, with each edge label increased by $6$ (mod
$10$); the arrow is the direction of travel from $v_0$. (b) The KnotInfo diagram of $5_2$ from
\cref{fig:std52}. The labels and the crossing points correspond one to one; at every crossing the
over- and under-strands are exchanged, so (a) is the mirror image of (b).}
\label{fig:pdcompare}
\end{figure}

\emph{The diagram.} The projection of $|w_{36}|$ along $D=(1,-1,4)$ is regular and has five crossings
(\cref{fig:polygon}b, \cref{fig:pdcompare}a; Lean: \lsrc{lean/Len52/Figure.lean}{20}{\texttt{fig\_crossings}}). We use this direction because
in it the crossings are well separated from each other and from the vertices, so the drawing is easy
to read. The certificate program's own list uses $(1,-19,40)$; its diagram has the same five crossings,
on the same pairs of edges, and the same PD code (Lean: \lsrc{lean/Len52/PD.lean}{146}{\texttt{w52\_pd\_eq}}, \lsrc{lean/Len52/Figure.lean}{22}{\texttt{fig\_pd\_eq}}).

\emph{Its PD code.} Number the $10$ edges of the diagram along the walk, starting at $v_0$, as in
\cref{sec:diagrams} (edge $1$ begins at the first passage after $v_0$). The PD code
computed from the projection (Lean: \lsrc{lean/Len52/Figure.lean}{22}{\texttt{fig\_pd\_eq}}) is
\[ [10,3,1,4],\ [6,1,7,2],\ [2,7,3,8],\ [4,9,5,10],\ [8,5,9,6]. \]

\begin{proposition}[Lean: \lsrc{lean/Len52/Figure.lean}{35}{\texttt{fig\_relabel}}, \lsrc{lean/Len52/PD.lean}{150}{\texttt{w52\_pd}}]\label{prop:pd}
Switching all five crossings of this code and adding $6$ to every edge label (mod $10$, labels
$1,\dots,10$) gives the KnotInfo code of $5_2$, crossing by crossing.
\end{proposition}
\begin{proof}
\emph{Switching a crossing} exchanges the roles of the two strands: the old over-strand becomes the new
under-strand. In $X[a,b,c,d]$ the over-strand consists of the edges $b$ and $d$, and its incoming edge
is the one whose label is one less than the other (mod $10$). The new crossing starts with that edge
and keeps the counter-clockwise order: it is $X[b,c,d,a]$ if $d\equiv b+1$, and $X[d,a,b,c]$ if
$b\equiv d+1$. Then add $6$ to each label. The five crossings become:
\begin{center}
\begin{tabular}{cccc}
\toprule
code of $w_{36}$ & switched & labels $+6$ & KnotInfo \\
\midrule
$[10,3,1,4]$ & $[3,1,4,10]$ & $[9,7,10,6]$ & $X_5$ \\
$[6,1,7,2]$ & $[1,7,2,6]$ & $[7,3,8,2]$ & $X_4$ \\
$[2,7,3,8]$ & $[7,3,8,2]$ & $[3,9,4,8]$ & $X_2$ \\
$[4,9,5,10]$ & $[9,5,10,4]$ & $[5,1,6,10]$ & $X_3$ \\
$[8,5,9,6]$ & $[5,9,6,8]$ & $[1,5,2,4]$ & $X_1$ \\
\bottomrule
\end{tabular}
\end{center}
For example, in $[10,3,1,4]$ the over-strand is $\{3,4\}$ with $4\equiv3+1$, so the switched crossing
is $[3,1,4,10]$, and adding $6$ gives $[9,7,10,6]$, which is $X_5$. The last column lists all five
crossings of the KnotInfo code.
\end{proof}

So the diagram of $|w_{36}|$ is the KnotInfo diagram of $5_2$ with every crossing switched, after
renumbering the edges. Switching every crossing of a diagram gives a diagram of the mirror image: in
coordinates $(X,Y,H)$ with $H$ the height, the reflection $(X,Y,H)\mapsto(X,Y,-H)$ keeps the
projection and reverses the order of the two heights at every crossing, so the reflected knot, which
is the mirror image, has the same diagram with every crossing switched. It remains to see that two diagrams with the same PD code show the same knot. The argument has
three steps.
\begin{enumerate}
\item A PD code lists, for each crossing, the four edge ends in counter-clockwise order and says which
pair is the under-strand. So it determines the \emph{rotation system} of the diagram's $4$-valent plane
graph (the cyclic order of the edges at each vertex), together with the crossing information.
\item A rotation system determines a connected graph embedded in the sphere $S^2$ up to a
homeomorphism of $S^2$ that maps vertices to vertices and edge ends to the corresponding edge
ends~\cite[\S3.2, Rotation systems]{MT01} (a rotation system
determines a cellular embedding in an orientable surface; here both diagram graphs are connected and
embedded in the plane, so that surface is the sphere for both). The statement holds for
multigraphs, with the rotation taken on edge-ends; the diagram graphs here have parallel edges (in the
twist region). So there is a homeomorphism $g$ of $S^2=\R^2\cup\{\infty\}$
carrying the first diagram onto the second, crossings to crossings, with the same over- and
under-strands. This $g$ preserves orientation: if it reversed it, it would carry the
counter-clockwise order of the four edge ends at a crossing $x$ to the clockwise order at $g(x)$.
But both PD codes list the same four edge ends in counter-clockwise order at $x$ and at $g(x)$, and a
cyclic order of four distinct ends is not equal to its reverse.
\item A diagram determines its knot up to equivalence. We put each knot into a thin spherical shell,
where the diagram lives on a sphere and the heights are radii.

\emph{Coordinates.} The linear map $L:p\mapsto(\pi_D(p),h_D(p))$ preserves orientation: its matrix has
rows $(D_z,0,-D_x)$, $(0,D_z,-D_y)$, $(D_x,D_y,D_z)$ and determinant $D_z(D_x^2+D_y^2+D_z^2)$, which is
$72>0$ for $D=(1,-1,4)$. So $L(K)$ is equivalent to $K$; its projection to the first two coordinates is
the diagram, and its third coordinate is the height. A viewer at large positive height sees the plane
with its standard orientation, the one to which the counter-clockwise order of the PD code refers.

\emph{The shell.} Let
\[ \sigma(X,Y)=\frac{(2X,\ 2Y,\ 1-X^2-Y^2)}{1+X^2+Y^2}, \]
the inverse stereographic projection of the plane onto the unit sphere $S^2$; near $(0,0)$ it is close to $(X,Y)\mapsto(2X,2Y,1)$, so it carries the
standard orientation of the plane to the orientation of $S^2$ seen from outside. Scale the heights of
$L(K)$ into $(-1/2,1/2)$ by a positive factor, and put $\Phi(X,Y,H)=(1+H/2)\,\sigma(X,Y)$. Then $\Phi$ is a
smooth embedding of $\R^2\times(-1,1)$ onto the open shell between the radii $1/2$ and $3/2$, minus the
radial segment under the south pole (which $\sigma$ misses); it sends height to radius, so a crossing's
over-strand goes to the outer point. Its Jacobian determinant has the same sign
everywhere (the domain is connected and $\Phi$ is an embedding), and it is positive at the origin, so
$\Phi$ preserves orientation. For $A$ large, the solid ellipsoid
$E=\{(X^2+Y^2)/A^2+(4H/3)^2\le1\}$ contains $L(K)$ and lies in $\R^2\times(-1,1)$. It is the image of
the unit ball under a linear map of positive determinant, so $\Phi$ restricted to $E$ is an
orientation-preserving smooth embedding of a $3$-disc. By the disc theorem~\cite[Ch.~8]{Hir76} there
is a diffeomorphism $F$ of $\R^3$, isotopic to the identity, with $F=\Phi$ on $E$. So $F(L(K))=\Phi(L(K))$
is equivalent to $K$. It lies in the shell over a
curve on $S^2$ (its \emph{radial projection}), which is the diagram transported by $\sigma$.

\emph{Same diagram, same knot.} Let $g$ be the homeomorphism of step~2, transported to $S^2$ by
$\sigma$; it preserves orientation. Its radial extension $G(rx)=r\,g(x)$ ($x\in S^2$, $r\ge0$) is an
orientation-preserving homeomorphism of $\R^3$, and it maps a knot in the shell over the first diagram
to a knot in the shell over the second, with the same over- and under-strands. So it remains to show:
two knots $K_0$, $K_1$ in the shell over the same curve $C\subset S^2$, with the same crossing
information, are equivalent. Write points of the shell as $(y,t)$ with $y\in S^2$ and radius $1+t/2$,
$t\in(-1,1)$, and let $h_0,h_1$ be the heights of $K_0,K_1$ over $C$ (two values over each crossing). We
build a homeomorphism that moves points only along the radial fibres $\{y\}\times[-1,1]$, is the
identity on the two boundary spheres of the closed shell, and carries $K_0$ to $K_1$.
Choose disjoint small closed discs $U_x\subset S^2$ about the crossings $x$, and homeomorphisms
$U_x\cong[-1,1]^2$ that take the under-arc and the over-arc of $C\cap U_x$ to the two axes. For
$y=(s,s')\in U_x$ put $u_j(y)=h_j(\text{under-point }s)$ and $o_j(y)=h_j(\text{over-point }s')$
($j=0,1$); if $U_x$ is small, $u_j<o_j$ on $U_x$, because the over-strand is higher at $x$. Let
$\phi^x_y$ be the map of $[-1,1]$ that is linear between the points $-1<u_0(y)<o_0(y)<1$ and sends them to
$-1<u_1(y)<o_1(y)<1$. Let $N$ be an open neighbourhood of $C$ minus the interiors of the discs that
contains no crossing and is so thin that $C\cap N$ is a union of disjoint arcs, and let $\rho:N\to C\cap N$
be a retraction ($\rho(y)=y$ for $y\in C\cap N$). Let $\phi^N_y$ be the map that is linear on both sides of $h_0(\rho(y))$ and sends it to
$h_1(\rho(y))$, fixing $\pm1$. Away from $C$ use the identity. Glue these maps with a partition of unity
on $S^2$ subordinate to the open cover by the interiors of the discs, $N$, and $S^2\setminus C$ (these
cover $S^2$: a point of $C$ on the boundary of a disc lies in $N$). Each map is an increasing
homeomorphism of $[-1,1]$ fixing $\pm1$, and depends continuously on $y$; a convex combination of such
maps is again one. At a point $y\in C$ only the disc maps and $\phi^N$ are used, and each of them sends
$h_0(y)$ to $h_1(y)$ (at a crossing, both heights), so the combination does too. Hence the glued map
$(y,t)\mapsto(y,\phi_y(t))$ is continuous and bijective on the compact Hausdorff space $S^2\times[-1,1]$,
so it is a homeomorphism of the closed shell; it is the identity on its boundary spheres; extended by the identity outside the shell, it is a homeomorphism of $\R^3$, orientation-preserving
because it is the identity on an open set, and it carries $K_0$ to $K_1$.
\end{enumerate}
Hence $\Kft$ is $5_2^*$, and $\Len(5_2)=\Len(5_2^*)\le36$. Independently, SnapPy~\cite{SnapPy}
identifies the complement of $|w_{36}|$ as the census manifold \texttt{m015}, the complement of
$5_2$, and by Gordon and Luecke~\cite{GL89} a knot is determined by its complement up to mirror image.

The name ``$5_2$'' is needed only here. If we \emph{define} $\Kft$ as the knot type of $|w_{36}|$, then
both bounds for $\Kft$ use only the diagram of $w_{36}$ itself and do not need the argument above: the lower bound
because the non-constant colouring of that diagram is checked directly, and the upper bound by
definition.

\begin{proof}[Proof of \cref{thm:main}]
By \cref{thm:lower}, every lattice polygon of type $5_2$ has at least $36$ edges, so
$\Len(5_2)\ge36$. By the argument above, $|w_{36}|$ is a lattice polygon with $36$ edges of type
$5_2^*$, so $\Len(5_2^*)\le36$; and $\Len(5_2)=\Len(5_2^*)$, because a reflection of the lattice maps a
polygon of type $5_2^*$ to one of type $5_2$ with the same number of edges (\cref{sec:prelim}). Hence
$\Len(5_2)=36$.
\end{proof}

\section{The formalisation and the computation}\label{sec:lean}

The Lean development (plain Lean~4.25, no Mathlib, about \num{4500} lines, in \ltree{lean}{\texttt{research/exact/lean}})
proves one main theorem:
\begin{lstlisting}
theorem no_short (T : List Nat → Prop) (hT : KnotClass T) (hTop : TopHyp T)
    (hComp : CompCert) : ∀ w, T w → 36 ≤ w.length
\end{lstlisting}
Here $T$ is any set of words. \lsrc{lean/Len52/Spec.lean}{147}{\texttt{KnotClass T}} says that $T$ is a knot class, (K1)--(K6) of
\cref{sec:normal}. \lsrc{lean/Len52/Statement.lean}{29}{\texttt{TopHyp T}} says that every regular diagram of a member
of $T$ has a non-constant Fox $7$-colouring; in Lean it is
\lean{$\forall$ D w, T w $\to$ (diagram D w).isSome $\to$ HasNontrivialColoring D w}, where \lsrc{lean/Len52/Diagram.lean}{119}{\texttt{diagram}} is the program
of \cref{sec:diagrams} that builds the diagram of the polygon of $w$ along $D$. \lsrc{lean/Len52/Cert.lean}{29}{\texttt{CompCert}} says
that every word returned by every part of the search passes the colouring test.

\paragraph{Where each hypothesis is established for $T=T_{5_2}$.}
\begin{itemize}[leftmargin=*]
\item \textbf{\lsrc{lean/Len52/Spec.lean}{147}{\texttt{KnotClass}}.} \Cref{cor:knotclass} proves it for $T_{5_2}$, from \cref{thm:deltamove}. The follow-up
Lean development proves it again in the kernel, for the class of polygons that are $\Delta$-equivalent
to a lattice image of a fixed polygon (\lsrc{lean44/Lean42/Knot.lean}{93}{\texttt{Lean42.knotClass}}, see after \cref{cor:knotclass}).
\item \textbf{\lsrc{lean/Len52/Statement.lean}{29}{\texttt{TopHyp}}.} \Cref{thm:fox} and \cref{lem:fiftytwo} prove it for $T_{5_2}$: every regular diagram
of a polygon of type $5_2$ or $5_2^*$ has $49$ Fox $7$-colourings, so a non-constant one. This proof speaks
about homeomorphisms of $\R^3$ and the knot group, and quotes textbook theorems, chiefly the Wirtinger
presentation of the knot group. The follow-up Lean development proves the hypothesis in the kernel, by a
different route that needs no knot groups, for the class of polygons that are $\Delta$-equivalent to a lattice
image of $|w_{36}|$ (\cref{sec:tophyp}).
\item \textbf{\lsrc{lean/Len52/Cert.lean}{29}{\texttt{CompCert}}.} It is a statement about a finite computation, described next.
\end{itemize}

\subsection{The topological hypothesis in Lean}\label{sec:tophyp}

\Cref{thm:fox} proves \lsrc{lean/Len52/Statement.lean}{29}{\texttt{TopHyp}} with the knot group, which a proof
assistant does not have at hand. This subsection describes a second proof of the hypothesis, checked by the Lean
kernel, for the class of polygons that are $\Delta$-equivalent to a lattice image of $|w_{36}|$. It replaces the
knot group by a direct count: the number of Fox $7$-colourings of a diagram, computed from the polygon, does not
change under any of the moves that generate $\Delta$-equivalence. The proof is in the follow-up development
(\ltree{lean44}{\texttt{research/exact/lean44}}, Lean~4.25 with Mathlib, about \num{33000} lines, of which \num{3900}
are the colouring certificates). Its theorems are:
\begin{lstlisting}
def P36 : List Pt := wpoly Len52.w52
theorem topHyp6_P36 : TopHyp6 (KnotType P36)
theorem no_short_P36 (hComp : Len52.CompCert) :
    ∀ w, KnotType P36 w → 36 ≤ w.length
\end{lstlisting}
\lean{\#print axioms} reports only \lean{propext}, \lean{Classical.choice} and \lean{Quot.sound} for both, and the
development contains no \lean{sorry}, \lean{axiom} or \lean{native\_decide}.

\paragraph{The statement.} \lsrc{lean44/Lean42/TopHypProof.lean}{37}{\texttt{P36}} is the polygon $|w_{36}|$, with
vertices in $\mathbb{Q}^3$. \lsrc{lean44/Lean42/Knot.lean}{34}{\texttt{KnotType P w}} says that $w$ is a polygon word and that $|w|$
is equivalent (\lsrc{lean44/Lean42/Delta.lean}{51}{\texttt{Lean42.Equiv}}) to the image of $P$ under a lattice symmetry.
\texttt{Equiv} is generated by the $\Delta$-moves of \cref{thm:deltamove}, together with three moves that do not
change the knot: rotating the list of vertices, reversing it, and translating all vertices by one vector.
\lsrc{lean44/Lean42/Main6.lean}{16}{\texttt{TopHyp6 T}} is \lsrc{lean/Len52/Statement.lean}{29}{\texttt{TopHyp T}} with $D$ restricted to
the six directions of the certificates. That is all that the proof of \lsrc{lean/Len52/Main.lean}{22}{\texttt{no\_short}} uses:
the direction it applies the hypothesis to is returned by the colouring test, which only tries these six.
\lsrc{lean44/Lean42/Main6.lean}{24}{\texttt{no\_short6}} is \lsrc{lean/Len52/Main.lean}{22}{\texttt{no\_short}} with this weaker
hypothesis, and \lsrc{lean44/Lean42/TopHypProof.lean}{136}{\texttt{no\_short\_P36}} applies it to $T=$
\texttt{KnotType P36}, which is a knot class by \lsrc{lean44/Lean42/Knot.lean}{93}{\texttt{Lean42.knotClass}}.

\paragraph{How to read it.} \lsrc{lean44/Lean42/TopHypProof.lean}{136}{\texttt{no\_short\_P36}} says: if the computation is correct,
then no polygon word with at most $34$ letters gives a polygon that is $\Delta$-equivalent to a lattice image of
$|w_{36}|$. Three facts from the text turn this into \cref{thm:lower}. First, $|w_{36}|$ has type $5_2^*$
(\cref{sec:upper}), so its lattice images have type $5_2$ or $5_2^*$ (\cref{lem:rigid}(c)). Second, the moves of
\texttt{Equiv} keep the knot type (\cref{thm:deltamove} and \cref{lem:rigid}(a),(b); a translation is an isotopy).
So \texttt{KnotType P36} is contained in $T_{5_2}$. Third, any two polygons of the same knot type are
$\Delta$-equivalent, by the converse of \cref{thm:deltamove}, which is quoted after its proof. So every polygon of
type $5_2$ or $5_2^*$ is $\Delta$-equivalent to $|w_{36}|$ or to its mirror image, and the mirror image is a lattice
image. Hence \texttt{KnotType P36} is exactly $T_{5_2}$.

\paragraph{Drawings and the count.} A direction is given by two rationals $(\alpha,\beta)$. The point
$p=(x,y,z)$ is drawn at $(x+\alpha z,\ y+\beta z)$, which is the projection along the vector $(-\alpha,-\beta,1)$.
The direction $D$ of \cref{sec:diagrams} is the case $\alpha=-D_x/D_z$, $\beta=-D_y/D_z$. A list of edges is
\emph{regular} for $(\alpha,\beta)$ (\lsrc{lean44/Lean42/GenDef.lean}{40}{\texttt{Reg}}) when:
\begin{itemize}
\item \emph{(vertices)} no edge is drawn as a point;
\item \emph{(adjacent edges)} two consecutive edges are drawn meeting only at the drawing of their common vertex;
\item \emph{(other pairs)} two edges with no common vertex are drawn disjoint, or crossing in one point that is
interior to both, with drawings that are not parallel;
\item \emph{(no triple points)} no two crossings on one edge are at the same point of the edge;
\item \emph{(heights)} at a crossing the two edges have different heights, so one is over the other.
\end{itemize}
These are the conditions that \lsrc{lean/Len52/Diagram.lean}{119}{\texttt{diagram}} checks
(\cref{sec:diagrams}). The \emph{signed Gauss code} (\lsrc{lean44/Lean42/PolyGauss.lean}{122}{\texttt{gevs}}) lists, edge by edge, the
crossings met along the edge, in order. For each crossing it records the name, whether the edge is over or under,
and the sign. The count \lsrc{lean44/Lean42/PolyGauss.lean}{130}{\texttt{colP R7}} is the number of ways to give each piece of the
polygon between two crossings a colour in $\Z/7$, such that the colour does not change at an over-passage, and
changes from $x$ to $2o-x$ at an under-passage whose over-strand has colour $o$. The colour does not change where
the strand passes over, so the colour is constant along an arc, and the count is the number of Fox $7$-colourings
of the diagram. In Lean the count is the trace of a product of $7\times7$ transfer matrices, one per entry of the
code, summed over the colours of the over-strands (\lsrc{lean44/Lean42/Gauss.lean}{203}{\texttt{colG}}).

\paragraph{The proof.} Fix a direction $D$ of the certificates, a word $w$ in \texttt{KnotType P36}, and suppose that
the diagram of $w$ along $D$ is regular. Write $d_0=(-D_x/D_z,-D_y/D_z)$.
\begin{enumerate}[label=(\arabic*)]
\item \emph{The target.} The lattice symmetry is one of $48$ explicit tables (\lsrc{lean44/Lean42/SymClass.lean}{75}{\texttt{isSym\_table}}),
say number $s$, and the image of $|w_{36}|$ under it is the polygon of the word $w_{36}$ with each letter
replaced by its image under table $s$ (\lsrc{lean44/Lean42/Ops.lean}{104}{\texttt{wpoly\_map}}). For each $s<48$ and each of the six
directions, a certificate checked by the kernel (\lsrc{lean44/Lean42/Certs.lean}{52}{\texttt{cert\_all}}, $288$ cases) gives a
regular diagram and eight different Fox $7$-colourings of it. So the image $Q$ is regular at $d_0$ and its count
there is more than $7$ (\lsrc{lean44/Lean42/CertLink.lean}{274}{\texttt{colP\_gt\_of\_symD}}).
\item \emph{The start.} The polygon $P=|w|$ is regular at $d_0$ (\lsrc{lean44/Lean42/RegBridge.lean}{503}{\texttt{reg\_of\_diagram}}).
\item \emph{One move at a time} (\lsrc{lean44/Lean42/Chain.lean}{58}{\texttt{step\_colP}}). Let $X\to Y$ be one generating move, with
$X$ and $Y$ both regular at a direction $(\alpha,\beta)$. Then $X$ and $Y$ have the same count at $(\alpha,\beta)$. For a
rotation of the list, the code is rotated, and the trace of a product does not change under a cyclic rotation
(\lsrc{lean44/Lean42/PolyGauss.lean}{192}{\texttt{colP\_rotate}}). For a translation, the code is the same up to the names of the crossings
(\lsrc{lean44/Lean42/PolyGauss.lean}{303}{\texttt{colP\_translate}}). For a reversal, every transfer matrix is symmetric, because
$x\mapsto2o-x$ is its own inverse, so the trace of the reversed product is the same
(\lsrc{lean44/Lean42/Reverse.lean}{320}{\texttt{colP\_reverse\_R7}}). For a $\Delta$-move that replaces $[a,b]$ by $[a,c]\cup[c,b]$, there
are two cases. If $c$ lies on the line $ab$, then $c$ lies strictly between $a$ and $b$, because the new polygon is
simple; the move only inserts a vertex into an edge, and the code does not change
(\lsrc{lean44/Lean42/ChainCol.lean}{72}{\texttt{delta\_coll}}). Otherwise the theorem \lsrc{lean44/Lean42/FanDelta.lean}{48}{\texttt{delta\_colEq}} needs one
more condition: the triangle $abc$ is not drawn as a segment. Its proof (\lsrc{lean44/Lean42/FanRec.lean}{210}{\texttt{FanCtx.delta}}) cuts
the triangle into thin triangles. They have a common corner on the open edge $(a,b)$, and they are separated by the
finitely many directions, seen from that corner, in which the drawing has a vertex or a crossing. The edge is moved
across one thin triangle at a time. Each such step changes the code by Reidemeister moves of the signed code (of
the first, second or third kind), a cyclic rotation, or a renaming of the crossings, and none of these changes the
number of colourings by any quandle (\lsrc{lean44/Lean42/Rm.lean}{105}{\texttt{ColEq}}).
\item \emph{One direction for the whole chain.} Since $P$ and $Q$ are equivalent, there is a finite list
$P=X_0,X_1,\dots,X_m=Q$ in which each $X_{i+1}$ comes from $X_i$ by a generating move or its inverse
(\lsrc{lean44/Lean42/Chain.lean}{30}{\texttt{equiv\_list}}). Every $X_i$ is simple, because $P$ is simple and each move keeps
simplicity (\lsrc{lean44/Lean42/TopHypProof.lean}{60}{\texttt{chain\_simple}}). Take directions on a line
$d_0+\varepsilon\,(1,k)$. \lsrc{lean44/Lean42/Dir.lean}{74}{\texttt{exists\_dir}} gives a slope $k$ and a finite set $B$ of values such
that, for every $\varepsilon\notin B$, every $X_i$ is regular and no triangle of three non-collinear vertices of the
chain is drawn as a segment. The reason is that each way of failing forces $\varepsilon$ to be a root of a polynomial
that is not identically zero. A drawn determinant, such as the drawn area of a triangle, is an affine function of the
direction (it is the triple product of the two edge vectors with $(-\alpha,-\beta,1)$), so it has at most one root once
it is not identically zero. The triple points need a quadratic condition, and the argument that it does not vanish
identically is \lsrc{lean44/Lean42/TripleIII.lean}{251}{\texttt{noTriple\_line}}. For such $\varepsilon$, step~(3) applies to each pair
$X_i,X_{i+1}$, so $P$ and $Q$ have the same count at $d_0+\varepsilon\,(1,k)$
(\lsrc{lean44/Lean42/Chain.lean}{80}{\texttt{chain\_colP}}).
\item \emph{Back to $d_0$.} A polygon that is regular at $d_0$ has the same signed Gauss code at
$d_0+\varepsilon\,(1,k)$ for all small $\varepsilon>0$ (\lsrc{lean44/Lean42/Open.lean}{740}{\texttt{Opn.gevs\_open}}). The parameters of
each crossing, its sign and the order of the heights are given by ratios of affine functions of $\varepsilon$. Each
of them is defined at $\varepsilon=0$, and a strict inequality between them that holds at $\varepsilon=0$ still holds
for small $\varepsilon$. One case needs a separate argument: two edges drawn on one line, disjoint. Then the
parameters of their meeting point do not depend on $\varepsilon\neq0$, so a crossing for one $\varepsilon$ would give
meetings at $\varepsilon=1$ and $\varepsilon=2$. The drawn points move affinely with $\varepsilon$, so the edges would also
meet at $\varepsilon=0$, which regularity at $d_0$ excludes (\lsrc{lean44/Lean42/Open.lean}{507}{\texttt{pairA\_coll}}).
\item \emph{Conclusion.} Apply~(5) to $P$ and to $Q$, and choose $\varepsilon>0$ smaller than both bounds and not in $B$.
$B$ is finite, so such an $\varepsilon$ exists. Then the count of $P$ at $d_0$ equals its count at
$d_0+\varepsilon(1,k)$, which equals that of $Q$ there by~(4), which equals that of $Q$ at $d_0$
(\lsrc{lean44/Lean42/TopHypProof.lean}{84}{\texttt{colP\_equiv}}). By~(1) this is more than $7$. Only $7$ colourings are constant, so the
diagram of $w$ along $D$ has a non-constant Fox $7$-colouring (\lsrc{lean44/Lean42/Match.lean}{607}{\texttt{hasNontrivialColoring\_of\_colP}}).
This is \lsrc{lean44/Lean42/TopHypProof.lean}{112}{\texttt{topHyp6\_P36}}.
\end{enumerate}

\paragraph{The computation.} By a one-line Lean lemma (\lsrc{lean/Len52/Cert.lean}{38}{\texttt{compCert\_of\_checks}}), \lsrc{lean/Len52/Cert.lean}{29}{\texttt{CompCert}} is
equivalent to the truth of \num{1358} closed Boolean terms $\mathtt{checkPart}\ n\ r$: for each even $n\le34$
and each part $r$, run the search for length $n$ restricted to part $r$ and check every returned word with
the certificate program. The executable \texttt{checkpart} evaluates exactly this term, prints the words and
a final line \texttt{RESULT \dots\ ok=true}, and exits with status $0$ if and only if the term is true. The
kernel does not evaluate these terms (about \NNodes{} search nodes); the compiled program does. All parts
ran on GitHub Actions, with the workflow \lroot{.github/workflows/lean-enum.yml}{\texttt{.github/workflows/lean-enum.yml}}, on free 4-core runners,
twenty at a time; length $34$ took about $1060$ core-hours.

The records are in the repository, and everything can be re-checked from them.
\begin{itemize}
\item \ltree{out/lean/parts}{\texttt{research/exact/out/lean/parts/}} holds the output and the log of each part, and
\ltree{out/lean/gha_runs}{\texttt{research/exact/out/lean/gha\_runs/}} the archived job logs of the GitHub runs.
\item \lfile{formal/verify_comp.py}{\texttt{research/exact/formal/verify\_comp.py}} accepts a part only if its log records exit status $0$,
its output ends with the \texttt{RESULT} line of that part with the stated number of words before it,
the SHA-256 of the output equals the logged one, and the log is byte-identical to the block printed by a
successful GitHub job whose commit has the sources of \texttt{checkpart} unchanged. It prints
\texttt{COMPCERT \dots\ HOLDS} when all \num{1358} parts are accepted, and writes the table of results,
part by part, in \lfile{out/lean/COMPCERT.txt}{\texttt{out/lean/COMPCERT.txt}}. It needs the full git history
(in a shallow clone, run \texttt{git fetch -{}-unshallow} first).
\item The output of each part is deterministic, so any part can be re-run
(\lean{lake build checkpart}, then \lfile{lean/CheckMain.lean}{\texttt{checkpart}} $n$ $r$) and its hash compared. Every part ran at least
twice, in two separate series of GitHub runs; we also re-ran 8 random parts in our container, recorded in
\lfile{out/lean/REPRO.txt}{\texttt{out/lean/REPRO.txt}}, and some parts with a build compiled by gcc instead of Lean's bundled clang,
recorded in \lfile{out/lean/COMPILER_CHECK.txt}{\texttt{out/lean/COMPILER\_CHECK.txt}}. All outputs agree byte for byte.
\end{itemize}
The compiled program agrees with a separate C\texttt{++} implementation of the same algorithm
(\cref{sec:cross}).

\paragraph{The archive.} Every Lean name, file name and directory name that is printed in orange in this paper is a link to its source,
which is in one commit of the repository,
\begin{center}\texttt{\ArchiveSHA}\end{center}
and the commit is frozen: it is the first commit of the branch
\texttt{archive/len52-v2}, which keeps only the files that this paper cites (the Lean sources, the records of the
computation, the scripts and the two workflows). Its file \lroot{ARCHIVE.md}{\texttt{ARCHIVE.md}} says
what each file is and how to re-run the proof and the check of the computation, and \lroot{MANIFEST.sha256}{\texttt{MANIFEST.sha256}} lists
the SHA-256 of every file. The branch keeps the history of the repository, because the GitHub runs are
identified by their commits.

\Cref{tab:deps} lists every result of the paper with its Lean name and what it depends on. Read from
the bottom up, it is the dependency chain of the proof: \lsrc{lean/Len52/Main.lean}{22}{\texttt{no\_short}} combines the normal form
(which needs only \lsrc{lean/Len52/Spec.lean}{147}{\texttt{KnotClass}}), PanDMONium (which needs only \dmon1--\dmon7, called
\lsrc{lean/Len52/Spec.lean}{110}{\texttt{Survive}} in Lean), the certificate lemma and the computation.

\begin{table}[t]
\centering
\caption{The results of the paper, their names in the Lean development, and their dependencies. ``Text''
means proved in this paper and entering the Lean theorem as a hypothesis.}
\label{tab:deps}
\small
\begin{tabularx}{\linewidth}{>{\raggedright\arraybackslash}p{3.3cm} >{\raggedright\arraybackslash}p{6.6cm} >{\raggedright\arraybackslash}X}
\toprule
Result & Lean name & Depends on \\
\midrule
\Cref{lem:parity} (parity) & \lsrc{lean/Len52/NormalForm.lean}{21}{\texttt{isPolygon\_length\_even}} & -- \\
\Cref{thm:deltamove} ($\Delta$-moves) & definitions \lsrc{lean44/Lean42/Delta.lean}{39}{\texttt{Lean42.DeltaMove}}, \lsrc{lean44/Lean42/Delta.lean}{51}{\texttt{Lean42.Equiv}}; the invariance of the knot type is text & -- \\
\Cref{lem:flip,lem:uturn,lem:rigid}, \cref{cor:knotclass} & hypothesis \lsrc{lean/Len52/Spec.lean}{147}{\texttt{KnotClass}} (text); \lsrc{lean44/Lean42/Knot.lean}{93}{\texttt{Lean42.knotClass}}, \lsrc{lean44/Lean42/Moves.lean}{31}{\texttt{Lean42.flip\_equiv}}, \lsrc{lean44/Lean42/Moves.lean}{146}{\texttt{Lean42.uturn\_equiv}} for the $\Delta$-class & \cref{thm:deltamove} \\
\dmon1--\dmon7 (\cref{def:dmon}) & \lsrc{lean/Len52/Spec.lean}{82}{\texttt{IsPolygon}}, \lsrc{lean/Len52/Spec.lean}{88}{\texttt{LexPos}}, \lsrc{lean/Len52/Spec.lean}{96}{\texttt{CurtainOK}}, \lsrc{lean/Len52/Spec.lean}{103}{\texttt{CornerOK}}, \lsrc{lean/Len52/Spec.lean}{110}{\texttt{Survive}} & definitions \\
\Cref{lem:curtain,lem:corner}, \cref{thm:normal} & \lsrc{lean/Len52/NF/Moves.lean}{83}{\texttt{curtainOK\_of\_min}}, \lsrc{lean/Len52/NF/Moves.lean}{132}{\texttt{cornerOK\_of\_min}}, \lsrc{lean/Len52/NormalForm.lean}{24}{\texttt{exists\_survivor}} & \lsrc{lean/Len52/Spec.lean}{147}{\texttt{KnotClass}} \\
\Cref{lem:state,lem:invariant}, \cref{thm:pandmonium} (PanDMONium) & \lsrc{lean/Len52/SearchProof.lean}{20}{\texttt{search\_complete}}, \lsrc{lean/Len52/SearchProof.lean}{27}{\texttt{search\_complete\_parts}} (files \ltree{lean/Len52/SP}{\texttt{SP/*.lean}}) & \lsrc{lean/Len52/Spec.lean}{110}{\texttt{Survive}} \\
\Cref{thm:fox} with \cref{lem:fiftytwo} & hypothesis \lsrc{lean/Len52/Statement.lean}{29}{\texttt{TopHyp}} (text) & Wirtinger presentation (quoted) \\
\lsrc{lean/Len52/Statement.lean}{29}{\texttt{TopHyp}} for the $\Delta$-class of $|w_{36}|$ (\cref{sec:tophyp}) & \lsrc{lean44/Lean42/TopHypProof.lean}{112}{\texttt{Lean42.topHyp6\_P36}}; \lsrc{lean44/Lean42/FanDelta.lean}{48}{\texttt{delta\_colEq}}, \lsrc{lean44/Lean42/Chain.lean}{80}{\texttt{chain\_colP}}, \lsrc{lean44/Lean42/Dir.lean}{74}{\texttt{exists\_dir}}, \lsrc{lean44/Lean42/Open.lean}{740}{\texttt{Opn.gevs\_open}}, \lsrc{lean44/Lean42/Certs.lean}{52}{\texttt{cert\_all}} & -- \\
\Cref{lem:fiftytwo} (49 colourings of every diagram of $5_2$) & text, not formalised & \cref{thm:fox} \\
non-constant colouring of the diagrams of $|w_{36}|$ & \lsrc{lean/Len52/Coloring.lean}{528}{\texttt{w52\_coloring}}, \lsrc{lean/Len52/Figure.lean}{27}{\texttt{fig\_coloring}} & -- \\
\Cref{lem:certsound} & \lsrc{lean/Len52/Coloring.lean}{332}{\texttt{colorCheck\_sound}}; \lsrc{lean/Len52/Coloring.lean}{497}{\texttt{square\_ok}} & -- \\
\lsrc{lean/Len52/Cert.lean}{29}{\texttt{CompCert}} from \num{1358} Booleans & \lsrc{lean/Len52/Cert.lean}{38}{\texttt{compCert\_of\_checks}} & the computation (this section) \\
\Cref{thm:lower} & \lsrc{lean/Len52/Main.lean}{22}{\texttt{no\_short}} & all of the above \\
\Cref{thm:lower} for the $\Delta$-class of $|w_{36}|$ & \lsrc{lean44/Lean42/TopHypProof.lean}{136}{\texttt{Lean42.no\_short\_P36}} & the computation; to read it as \cref{thm:lower}, the converse of \cref{thm:deltamove} (quoted) \\
Upper bound, \cref{prop:pd} & \lsrc{lean/Len52/Coloring.lean}{520}{\texttt{w52\_polygon}}, \lsrc{lean/Len52/PD.lean}{150}{\texttt{w52\_pd}}, \lsrc{lean/Len52/Figure.lean}{22}{\texttt{fig\_pd\_eq}}, \lsrc{lean/Len52/Figure.lean}{35}{\texttt{fig\_relabel}} & the argument of \cref{sec:upper}, only for the name \\
\Cref{cor:trefoil} & \lsrc{lean/Len52/SearchProof.lean}{20}{\texttt{search\_complete}}, \lsrc{lean/Len52/NormalForm.lean}{24}{\texttt{exists\_survivor}}, \lsrc{lean/Len52/Figure.lean}{58}{\texttt{wTre\_pd}} & the runs $n\le24$; the argument of \cref{sec:upper} for the name \\
\bottomrule
\end{tabularx}
\end{table}

\paragraph{The statement.} To read the theorem one must read the definitions (polygon words, the moves
and \lsrc{lean/Len52/Spec.lean}{147}{\texttt{KnotClass}}, regular diagrams and Fox equations, \lsrc{lean/Len52/Statement.lean}{29}{\texttt{TopHyp}}, \lsrc{lean/Len52/Cert.lean}{29}{\texttt{CompCert}}) and the
statement of \lsrc{lean/Len52/Main.lean}{22}{\texttt{no\_short}}; the kernel checks the proof from them. \lean{\#print axioms} reports
only \lean{propext}, \lean{Classical.choice} and \lean{Quot.sound}. The sources contain no
\lean{sorry}, \lean{native\_decide}, \lean{implemented\_by} or \lean{extern}, and a GitHub workflow,
\lroot{.github/workflows/lean-proof.yml}{\texttt{.github/workflows/lean-proof.yml}},
rebuilds everything from a clean checkout and prints the axioms.

\paragraph{The program is the proof object.} \Cref{thm:pandmonium} is proved about the very program
that was run. The search is written in a functional style that the kernel can reason about: walk data
in immutable lists, explicit structural recursion on the remaining steps, and a single mutable occupancy
array, which the compiler updates in place. It is a line-by-line port, by the authors, of a
C\texttt{++} program. Where the runs are unsplit ($n\le26$), both programs visit exactly the same number
of nodes (\cref{sec:cross}).

\section{Independent cross-checks}\label{sec:cross}

None of the following is needed for the proof; each one tests it.
\begin{itemize}
\item \textbf{A second implementation.} The C\texttt{++} enumerator \lfile{enum.cpp}{\texttt{enum.cpp}} in its cross-check mode implements
the same algorithm separately (the Lean search is a port of it by the authors). For every length it
returns the same set of words, and for unsplit runs ($n\le26$) exactly the same number of nodes. For
split runs the two programs split differently, so only the words are compared.
\item \textbf{Independent re-implementations of the definitions.} A Python implementation of the
projection and the colouring count, \lfile{formal/projections.py}{\texttt{formal/projections.py}}, finds exactly $7$ colourings for every returned word,
and a Python implementation of \dmon1--\dmon7, written from the Lean definitions alone,
\lfile{formal/crosscheck/survive.py}{\texttt{formal/crosscheck/survive.py}}, accepts every returned word.
\item \textbf{The trefoil census.} Of the 56 words returned at length 24, 50 have non-constant
$3$-colourings, so they are knotted (the other 6 have only constant $3$-colourings). The closure of
these 50 under corner flips and lattice symmetries is the full set of 3328 shortest trefoil polygons
known from~\cite{JvRR11}. A missing branch of the search would show up as a missing class.
\end{itemize}

\section{Discussion}\label{sec:discussion}

The value $\Len(5_2)=36$ is, to our knowledge, the first exact minimal lattice length beyond the three
reported before, and the first whose normal form, search and certificates are checked by a proof assistant. Reaching length 40, which would settle $\Len(6_1)$, $\Len(6_2)$,
$\Len(6_3)$ and $\Len(3_1\#3_1)$, all believed to be 40, needs roughly $50$ times the present
computation, or stronger DMON tests. Finding such tests (new conditions that a well-chosen shortest
polygon must satisfy, and that can be checked in the middle of a walk) is the most direct way to push
the method further.

\section*{Acknowledgements}
We thank Professor K.~V.~Srikanth. The diagrams were prepared with the help of Claude (Anthropic),
which also assisted with the code. The figures were drawn with Matplotlib~\cite{Hun07} and
NumPy~\cite{Har20}.

\bibliographystyle{plainurl}
\bibliography{len52}

@article{Diao93,
  author  = {Yuanan Diao},
  title   = {Minimal knotted polygons on the cubic lattice},
  journal = {Journal of Knot Theory and Its Ramifications},
  volume  = {2},
  number  = {4},
  pages   = {413--425},
  year    = {1993},
  doi     = {10.1142/S0218216593000234}
}

@article{Sch09,
  author  = {Robert Scharein and Kai Ishihara and Javier Arsuaga and Yuanan Diao and Koya Shimokawa and Mariel Vazquez},
  title   = {Bounds for the minimum step number of knots in the simple cubic lattice},
  journal = {Journal of Physics A: Mathematical and Theoretical},
  volume  = {42},
  number  = {47},
  pages   = {475006},
  year    = {2009},
  doi     = {10.1088/1751-8113/42/47/475006}
}

@article{JvRR11,
  author  = {E. J. Janse van Rensburg and A. Rechnitzer},
  title   = {Minimal knotted polygons in cubic lattices},
  journal = {Journal of Statistical Mechanics: Theory and Experiment},
  year    = {2011},
  pages   = {P09008},
  doi     = {10.1088/1742-5468/2011/09/P09008}
}

@incollection{Fox62,
  author    = {Ralph H. Fox},
  title     = {A quick trip through knot theory},
  booktitle = {Topology of 3-Manifolds and Related Topics},
  editor    = {M. K. Fort},
  publisher = {Prentice-Hall},
  pages     = {120--167},
  year      = {1962}
}

@article{Prz98,
  author  = {J{\'o}zef H. Przytycki},
  title   = {3-coloring and other elementary invariants of knots},
  journal = {Banach Center Publications},
  volume  = {42},
  pages   = {275--295},
  year    = {1998}
}

@book{BZ,
  author    = {Gerhard Burde and Heiner Zieschang},
  title     = {Knots},
  edition   = {2nd},
  series    = {de Gruyter Studies in Mathematics},
  volume    = {5},
  publisher = {de Gruyter},
  year      = {2003}
}

@book{Rol76,
  author    = {Dale Rolfsen},
  title     = {Knots and Links},
  publisher = {Publish or Perish},
  year      = {1976}
}

@book{MT01,
  author    = {Bojan Mohar and Carsten Thomassen},
  title     = {Graphs on Surfaces},
  publisher = {Johns Hopkins University Press},
  year      = {2001}
}

@article{Rei27,
  author  = {Kurt Reidemeister},
  title   = {Elementare {B}egr{\"u}ndung der {K}notentheorie},
  journal = {Abhandlungen aus dem Mathematischen Seminar der Universit{\"a}t Hamburg},
  volume  = {5},
  pages   = {24--32},
  year    = {1927}
}

@inproceedings{Lean4,
  author    = {Leonardo de Moura and Sebastian Ullrich},
  title     = {The {L}ean 4 Theorem Prover and Programming Language},
  booktitle = {Automated Deduction -- CADE 28},
  series    = {Lecture Notes in Computer Science},
  volume    = {12699},
  pages     = {625--635},
  publisher = {Springer},
  year      = {2021},
  doi       = {10.1007/978-3-030-79876-5_37}
}

@misc{SnapPy,
  author       = {Marc Culler and Nathan M. Dunfield and Matthias Goerner and Jeffrey R. Weeks},
  title        = {Snap{P}y, a computer program for studying the geometry and topology of 3-manifolds},
  howpublished = {\url{https://snappy.computop.org}}
}

@misc{KnotInfo,
  author       = {Charles Livingston and Allison H. Moore},
  title        = {Knot{I}nfo: Table of Knot Invariants},
  howpublished = {\url{https://knotinfo.math.indiana.edu}},
  note         = {Accessed November 2026}
}

@book{Liv93,
  author    = {Charles Livingston},
  title     = {Knot Theory},
  series    = {Carus Mathematical Monographs},
  volume    = {24},
  publisher = {Mathematical Association of America},
  year      = {1993}
}

@book{Lic97,
  author    = {W. B. Raymond Lickorish},
  title     = {An Introduction to Knot Theory},
  series    = {Graduate Texts in Mathematics},
  volume    = {175},
  publisher = {Springer},
  year      = {1997}
}

@book{Rei32,
  author    = {Kurt Reidemeister},
  title     = {Knotentheorie},
  series    = {Ergebnisse der Mathematik und ihrer Grenzgebiete},
  volume    = {1},
  publisher = {Springer},
  year      = {1932}
}

@article{Ham61,
  author  = {J. M. Hammersley},
  title   = {The number of polygons on a lattice},
  journal = {Mathematical Proceedings of the Cambridge Philosophical Society},
  volume  = {57},
  number  = {3},
  pages   = {516--523},
  year    = {1961},
  doi     = {10.1017/S030500410003557X}
}

@article{Cli13,
  author  = {Nathan Clisby},
  title   = {Calculation of the connective constant for self-avoiding walks via the pivot algorithm},
  journal = {Journal of Physics A: Mathematical and Theoretical},
  volume  = {46},
  number  = {24},
  pages   = {245001},
  year    = {2013},
  doi     = {10.1088/1751-8113/46/24/245001}
}

@book{MS93,
  author    = {Neal Madras and Gordon Slade},
  title     = {The Self-Avoiding Walk},
  publisher = {Birkh{\"a}user},
  year      = {1993}
}

@article{GL89,
  author  = {C. McA. Gordon and J. Luecke},
  title   = {Knots are determined by their complements},
  journal = {Journal of the American Mathematical Society},
  volume  = {2},
  number  = {2},
  pages   = {371--415},
  year    = {1989},
  doi     = {10.2307/1990979}
}

@book{Moi77,
  author    = {Edwin E. Moise},
  title     = {Geometric Topology in Dimensions 2 and 3},
  series    = {Graduate Texts in Mathematics},
  volume    = {47},
  publisher = {Springer},
  year      = {1977}
}

@book{Hir76,
  author    = {Morris W. Hirsch},
  title     = {Differential Topology},
  series    = {Graduate Texts in Mathematics},
  volume    = {33},
  publisher = {Springer},
  address   = {New York},
  year      = {1976}
}

@article{Hun07,
  author  = {Hunter, John D.},
  title   = {Matplotlib: A {2D} Graphics Environment},
  journal = {Computing in Science \& Engineering},
  volume  = {9},
  number  = {3},
  pages   = {90--95},
  year    = {2007},
  doi     = {10.1109/MCSE.2007.55}
}

@article{Har20,
  author  = {Harris, Charles R. and Millman, K. Jarrod and van der Walt, St{\'e}fan J. and others},
  title   = {Array programming with {NumPy}},
  journal = {Nature},
  volume  = {585},
  pages   = {357--362},
  year    = {2020},
  doi     = {10.1038/s41586-020-2649-2}
}

\end{document}